\documentclass[11pt]{amsart}

\usepackage[T1]{fontenc}
\usepackage{lmodern,mathtools,amssymb}
\usepackage[a4paper,hmargin=27mm,vmargin=29mm,headheight=15pt,headsep=7mm]{geometry}
\usepackage[expansion=false]{microtype}
\usepackage{enumitem}
\usepackage{xcolor}
\usepackage[noadjust,nocompress]{cite}
\definecolor{citegreen}{RGB}{0,98,52}
\usepackage[colorlinks=true,urlcolor=blue,linkcolor=blue,citecolor=citegreen,bookmarksnumbered]{hyperref}
\hypersetup{pdftitle={Hölder continuity of the time derivative for parabolic p-Laplace equations},
  pdfauthor={Takwon Kim and Hyungsung Yun},
  pdfkeywords={parabolic p-Laplacian, time derivative, Hölder continuity, intrinsic scaling}}
\allowdisplaybreaks[2]
\setlist[enumerate]{leftmargin=*,itemsep=2pt,topsep=4pt}
\numberwithin{equation}{section}
\DeclareMathOperator*{\osc}{ess\,osc}
\newcommand{\esup}{\operatorname*{ess\,sup}}
\newcommand{\einf}{\operatorname*{ess\,inf}}
\newcommand{\step}[1]{\par\smallskip\noindent\textit{#1.}\enspace}

\theoremstyle{plain}
\newtheorem{theorem}{Theorem}[section]

\newtheorem{lemma}[theorem]{Lemma}
\newtheorem{corollary}[theorem]{Corollary}
\newtheorem{proposition}[theorem]{Proposition}

\theoremstyle{definition}
\newtheorem*{definition}{Definition}
\newtheorem{remark}[theorem]{Remark}

\makeatletter
\@namedef{subjclassname@2020}{\textup{2020} Mathematics Subject Classification}
\makeatother

\title[The time derivative for parabolic $p$-Laplace equations]
{H\"older continuity of the time derivative for parabolic $p$-Laplace equations}

\author{Takwon Kim}
\address{School of Mathematics, Statistics and Data Science, Sungshin Women’s University, Seoul 02844, Republic of Korea}
\email{takwon@sungshin.ac.kr}

\author{Hyungsung Yun}
\address{Department of Mathematics, Changwon National University, 20 Changwondaehak-ro, Uichang-gu, Changwon-si, Gyeongsangnam-do, 51140, Republic of Korea}
\email{hyungsung@changwon.ac.kr}

\thanks{Takwon Kim has been supported by the National Research Foundation of Korea (NRF) grant funded by the Korea government (MSIT) (No. RS-2024-00351151). Hyungsung Yun has been supported by the National Research Foundation of Korea (NRF) grant funded by the Korea government (MSIT) (RS-2026-25469633).}

\begin{document}
\begin{abstract}
We prove that the time derivative of a locally bounded weak solution to the parabolic $p$-Laplace equation is locally H\"older continuous for every $p>2$.
We make use of the local boundedness of the time derivative and the fact that
the H\"older exponent of the gradient of a $p$-harmonic function can be taken
strictly larger than $1/(p-1)$.
We also construct a travelling wave showing that the second time derivative need not exist.
\end{abstract}
\maketitle
%
%
\section{Introduction}\label{sec:intro}
In this paper, we study the regularity in time of locally bounded
weak solutions to the degenerate parabolic $p$-Laplace equation
\begin{equation}\label{eq:p}
	u_t=\Delta_p u\coloneqq\operatorname{div}(|Du|^{p-2}Du),
\end{equation}
where $p>2$.

As observed by Lee--Lian--Yun--Zhang \cite{LLYZ}, under the natural
scaling of \eqref{eq:p}, the optimal H\"older exponent $1/(p-1)$
of $Du$ in $x$ corresponds to the Lipschitz continuity of $u$ in $t$.
Motivated by this observation, they proved the local boundedness
of $u_t$ in \cite[Theorem~1.1]{LLYZ}.

It is then natural to ask how much further the regularity of $u$
in time can be improved. For instance, let us consider the solution
\begin{equation}\label{eq:drift}
    u(x,t)=t+\frac{|x_1|^{p'}}{p'},
\end{equation}
where $p'=p/(p-1)$. Since $|Du(x,t)|=|x_1|^{p'-1}$, this example
shows that the H\"older exponent $p'-1$ of $Du$ in $x$ cannot be
improved in general. On the other hand, $u$ is affine in $t$.

Let us next consider the Barenblatt solution to \eqref{eq:p}
(see \cite[(2.1)]{KN}),
\begin{equation*}
	U(x,t)=t^{-n/\lambda}  \left(1-\frac{p-2}{p\lambda^{p'-1}} \left(\frac{|x|}{t^{1/\lambda}}\right)^{p'}\right)_+^{\frac{p-1}{p-2}},  \quad t>0,
\end{equation*}
where $\lambda=n(p-2)+p$. Since $U(\cdot,1)$ is continuously
differentiable, we may differentiate the self-similarity relation
\begin{equation*}
	U(x,t)=t^{-n/\lambda}U(t^{-1/\lambda}x,1)
\end{equation*}
with respect to $t$ to obtain
\begin{equation*}
	\lambda t U_t(x,t)=-nU(x,t)-x\cdot DU(x,t).
\end{equation*}
Thus, by the local H\"older continuity of $DU$ in $x$ and $t$
\cite{DF,W}, $U_t$ is locally H\"older continuous in both variables
for $t>0$, even across the free boundary. This suggests that $u_t$
may be locally H\"older continuous in $x$ and $t$ for general
solutions to \eqref{eq:p}.

We may further ask whether $u$ is twice differentiable in $t$.
Let us examine what happens when the free boundary of $U$ passes
through a fixed point $x_0$ at time $t_0>0$. At $x=x_0$, we have
\begin{equation*}
	U(x_0,t)=t^{-n/\lambda}  \left(1-\left(\frac{t_0}{t}\right)^{p'/\lambda}\right)_+^{\frac{p-1}{p-2}}.
\end{equation*}
Since $1-(t_0/t)^{p'/\lambda}$ has a simple zero at $t=t_0$,
we have $U_t(x_0,t)=0$ for $0<t\le t_0$ and
\begin{equation*}
	U_t(x_0,t_0+h)=c h^{\frac{1}{p-2}}(1+o(1)) \quad\text{as }h\to0^+
\end{equation*}
for some $c>0$. Hence $U_{tt}(x_0,t_0)$ does not exist for $p\ge3$,
whereas $U_{tt}(x_0,t_0)=0$ for $2<p<3$.

In this paper, we prove that $u_t$ is locally H\"older continuous
in both $x$ and $t$ for every $p>2$. We also show that $u$ need
not be twice differentiable in $t$ even when $2<p<3$. Indeed, for
every $p>2$, the travelling wave constructed in
Proposition~\ref{wave} satisfies $u_t=1$ on $\{x_1=t\}$,
and $u_{tt}$ does not exist there.
\subsection{Main results}
Our first result is the following interior H\"older estimate for $u_t$.
\begin{theorem}\label{main}
Let $n\ge1$ and $p>2$. Suppose that $u$ is a weak solution to \eqref{eq:p} in $Q_1$ with $\|u\|_{L^\infty(Q_1)}\le M_0$.
Then $u$ is differentiable with respect to $t$ at every point of $Q_1$.
Moreover, for some $\alpha=\alpha(n,p)\in(0,p'-1)$ and $C=C(n,p,M_0)>0$, we have
\begin{equation}\label{holder}
	|u_t(x,t)-u_t(y,s)|\le C\bigl(|x-y|+|t-s|^{1/p'}\bigr)^\alpha \quad\text{for all }(x,t),(y,s)\in Q_{1/2}.
\end{equation}
\end{theorem}

We next establish an intrinsic oscillation estimate for $u_t$ in cylinders whose time scale depends on the value of $u_t$ at the center.
In particular, if $u_t$ vanishes at the center, we obtain the same
decay of the oscillation over a longer time interval.
\begin{theorem}\label{intrinsic}
Let $u$ and $\alpha$ be as in Theorem~\ref{main}. Then there exist
constants $c\in(0,1)$ and $C\ge1$, depending only on $n$, $p$ and
$M_0$, such that for every $(x,t)\in Q_{1/2}$ and $0<r\le1/8$,
we have
\begin{equation}\label{eq:intrinsic}
	\osc_{\mathcal{Q}_r[u_t](x,t)} u_t \leq Cr^\alpha,
\end{equation}
where $\mathcal{Q}_r[u_t](x,t)$ is the intrinsic cylinder defined
in \eqref{eq:hatQ}. Moreover, if $Du(x,t)=0$, then
\begin{equation}\label{eq:stationary}
\begin{aligned}
	\sup_{\mathcal{Q}_r[u_t](x,t)} |Du| &\leq C [r(|u_t(x,t)|+r^\alpha) ]^{p'-1},\\
	\sup_{\mathcal{Q}_r[u_t](x,t)} |u-u(x,t)| &\leq Cr [r(|u_t(x,t)|+r^\alpha) ]^{p'-1}.
\end{aligned}
\end{equation}
\end{theorem}
For the solution in \eqref{eq:drift}, we have $Du(0,t)=0$ and
$\sup_{B_r}|u(\cdot,t)-u(0,t)|=r^{p'}/p'$. If $u_t$ also
vanishes at a point where $Du=0$, Theorem~\ref{intrinsic} gives
a higher order of growth in both space and time.
\begin{corollary}\label{zeros}
Let $u$ and $\alpha$ be as in Theorem~\ref{main}. Suppose that
$Du(x,t)=0$ and $u_t(x,t)=0$ for some $(x,t)\in Q_{1/2}$.
Then for $0<r\leq1/16$ and $(y,s)\in Q_1$ satisfying
\begin{equation*}
	(y,s)\in\mathcal{Q}_r^{r^\alpha}(x,t) \quad\text{or}\quad
	(x,t)\in\mathcal{Q}_r^{r^\alpha}(y,s),
\end{equation*}
we have
\begin{equation}\label{eq:zero}
	|Du(y,s)|\le Cr^{(1+\alpha)(p'-1)} \quad\text{and}\quad
	|u(y,s)-u(x,t)|\le Cr^{1+(1+\alpha)(p'-1)}.
\end{equation}
\end{corollary}
We next improve the H\"older estimate for $u_t$ in the time variable
at points where $u_t$ vanishes, without any assumption on $Du$.
\begin{corollary}\label{twosided}
Let $u$ and $\alpha$ be as in Theorem~\ref{main}. Then for all
$(x,t),(y,s)\in Q_{1/2}$, we have
\begin{equation}\label{eq:both}
\begin{aligned}
	& |u_t(x,t)-u_t(y,s)| \\
	&\quad \leq C\left(|x-y|^\alpha+ |t-s|^{\frac{\alpha}{p'-\alpha(2-p')}}  +  (|t-s|\min\{|u_t(x,t)|,|u_t(y,s)|\}^{2-p'} )^{\frac{\alpha}{p'}} \right).
 \end{aligned}
\end{equation}
In particular, if $u_t(x,t)=0$, then
\begin{equation*}
	|u(x,s)-u(x,t)|\le C|t-s|^{1+\frac{\alpha}{p'-\alpha(2-p')}}
\end{equation*}
for all $s$ such that $(x,s)\in Q_{1/2}$.
\end{corollary}

\subsubsection*{Time regularity of the gradient and blow-up limits}
In Section~\ref{sec:profiles}, we derive two consequences of
Theorem~\ref{main}. By \cite[Theorem~1.2]{LLYZ} and
\cite[Theorem~1.1]{LO}, $Du$ is H\"older continuous with exponent
$p'-1$ in $x$ and $1/p$ in $t$. While the exponent in $x$ is
optimal by \eqref{eq:drift}, the one in $t$ can be improved.
Indeed, in Corollary~\ref{cor:timegradient}, we use the H\"older
continuity of $u_t$ in $x$ to improve the exponent of $Du$ in $t$ to
\begin{equation*}
 \frac{p'-1}{p'-\alpha}>\frac{p'-1}{p'}=\frac1p .
\end{equation*}

To see the significance of this improvement, let $(x_0,t_0)$ be
an interior point where $Du(x_0,t_0)=0$. Under the scaling
$(y,s)\mapsto(x_0+ry,t_0+r^{p'}s)$, the exponent $1/p$ gives
only a uniform bound for the oscillation in time of the rescaled
gradient on compact sets. With the improved exponent, this
oscillation tends to zero as $r\to0$. In fact, by Proposition~\ref{prop:profiles},
from any sequence of radii tending to zero we can extract a
subsequence along which
\begin{equation*}
 \frac{u(x_0+ry,t_0+r^{p'}s)-u(x_0,t_0)}{r^{p'}}
 \longrightarrow P(y)+u_t(x_0,t_0)s
 \quad\text{in }C^1_{\rm loc}(\mathbb{R}^n\times\mathbb{R}),
\end{equation*}
where $\Delta_p P=u_t(x_0,t_0)$ in $\mathbb{R}^n$.
In particular, every blow-up limit at $(x_0,t_0)$ is affine in
time with slope $u_t(x_0,t_0)$. If $u_t(x_0,t_0)=0$, the whole
family converges to zero.
\subsection{Historical background}

Much of the work on the differentiability of weak solutions to
\eqref{eq:p} has been concerned with the regularity of $Du$.
Let us first recall some of these results before discussing the
regularity of $u_t$.

\subsubsection*{Regularity of the solution and its gradient}
One of the difficulties in extending the De Giorgi--Nash--Moser
theory \cite{DG,Nash,Moser} to \eqref{eq:p} is that the time
scale depends on the size of the solution. By choosing the length
of the time interval according to the oscillation of $u$,
DiBenedetto \cite{DiB86} and Chen--DiBenedetto \cite{CD88,CD92}
obtained local H\"older estimates for degenerate and singular
parabolic equations, respectively. This idea of intrinsic scaling
also plays an important role in the proof of Harnack inequalities
and lower bounds for nonnegative solutions and supersolutions
\cite{DB88,DGV,DGV08,DGV10,Kuu}. We refer to the monographs
\cite{DiB,Urb} for a detailed account of this method.

As for the gradient, Alikakos--Evans \cite{AE} proved the
continuity of $Du$ for the scalar equation. For degenerate
parabolic systems, DiBenedetto--Friedman \cite{DF84} established
the local boundedness of $Du$ and obtained a modulus of continuity
for $Du$. The local H\"older continuity of $Du$ in both $x$ and $t$
was then proved by DiBenedetto--Friedman \cite{DF} and Wiegner
\cite{W}. For boundary and global gradient estimates, we refer to
\cite{CD89,Lie,Bog,BDLS,StrunkB}. The decay of nonnegative
solutions vanishing on a portion of the lateral boundary was
studied in \cite{AKN,Av}.

For the inhomogeneous equation $u_t-\Delta_p u=f$, the regularity
of $u$ depends on the integrability of $f$ in $x$ and $t$.
For H\"older estimates for $u$, see \cite{DTU14,LZtime,DLZ26}.
Higher integrability and Calder\'on--Zygmund estimates for $Du$
have been studied for a variety of parabolic systems
\cite{KL,DAM07,DABDM26,DAM26,DBDGL}. For equations with measure
data, pointwise estimates for $Du$ in terms of parabolic potentials
were obtained in \cite{DKM13,DKM14R,DDZ22}. In particular, for
$p>2$, Kuusi--Mingione \cite{DKM14L} proved the continuity of $Du$
when $f$ belongs to the Lorentz space $L(n+2,1)$.

Recently, B\"ogelein--Duzaar--Gianazza--Liao--Scheven
\cite{DBDGLS26} proved the local H\"older continuity of $Du$ for
bounded weak solutions of parabolic systems with flux
$a(x,t)|Du|^{p-2}Du$, where $a$ is bounded above and below by
positive constants, H\"older continuous in $x$ and merely measurable
in $t$. See also \cite{DOSS24,DS25,DBDGLS26} for systems with
Uhlenbeck structure and doubly nonlinear equations, and
\cite{DKKM23,DK25,DOh26} for parabolic double-phase systems.

\subsubsection*{Related equations}
The equivalence of weak and viscosity solutions to \eqref{eq:p}
was established by Juutinen--Lindqvist--Manfredi \cite{JLM}.
For the comparison principle for viscosity solutions, see
\cite{OS}. Siltakoski \cite{Sil} proved the equivalence for
equations with a right-hand side depending on $Du$. For higher
integrability of $Du$ in the presence of such terms, see
\cite{LZsrc}.

The viscosity approach also allows one to study the equations
\begin{equation*}
 u_t=|Du|^\gamma\left(\Delta u+(p-2)
 \frac{D^2u\,Du\cdot Du}{|Du|^2}\right)+f,\quad \gamma>-1,
\end{equation*}
where the operator is written at points where $Du\ne0$.
For $f=0$, we recover \eqref{eq:p} when $\gamma=p-2$ and the
normalized parabolic $p$-Laplace equation when $\gamma=0$.
For the latter equation, we refer to \cite{MPR} for a mean value characterization
and to \cite{Does,GBG13,GBGDir,GBG15} for the Dirichlet problem
and gradient estimates, including an inhomogeneous variant.
Jin--Silvestre \cite{GJS} proved the H\"older continuity of $Du$
for $\gamma=0$ and $f=0$. Imbert--Jin--Silvestre \cite{IJS}
extended this result to $\gamma>-1$.
For gradient estimates with a nonzero right-hand side and for
intrinsic Harnack inequalities, we refer to
\cite{GAP,GAtt,GAR,GABM} and \cite{GKS}, respectively.

Related gradient estimates have been obtained for equations with
variable exponents or nonhomogeneous degeneracy \cite{GFZ21,GFZ23},
for fully nonlinear equations \cite{GLLY,WangAs} and for the
normalized Finsler $p$-Laplacian \cite{GGar}. See also
\cite{GAS,GWZJ} for improved exponents near $(p,\gamma)=(2,0)$
and \cite{LLYZb} for boundary H\"older gradient estimates.

\subsubsection*{Regularity in time}
The H\"older continuity of $Du$ in $t$ gives no direct estimate
for $u_t$. To see this, let $a$ be a measurable function of $t$
with $1\le a\le2$. Then
\begin{equation*}
 u(x,t)=\frac{|x_1|^{p'}}{p'}+\int_0^t a(s)\,ds
 \quad\text{solves}\quad
 u_t=\operatorname{div}\bigl(a(t)|Du|^{p-2}Du\bigr).
\end{equation*}
Although $Du$ is independent of $t$, we have $u_t=a(t)$ almost
everywhere. In particular, $u_t$ may have a jump discontinuity.

Let us return to \eqref{eq:p}. For the Cauchy problem in
$\mathbb{R}^n$ with $L^1$ initial data, Alikakos--Rostamian
\cite{AR} proved in 1982 that
$u$ is Lipschitz continuous in space and time for positive times.
For the regularizing effect of homogeneity in evolution equations,
see \cite{BC,Hau}. For initial-boundary value problems with nonnegative,
time-independent forcing, Hao--Li--Zhao \cite{HLZsing,DHLZ26}
obtained Lipschitz estimates in time away from the initial time.

For local weak solutions to \eqref{eq:p}, Lindqvist \cite{Lind}
proved that $u_t\in L^{p'}_{\rm loc}$ and observed that the local
boundedness of $Du$ further implies that $u_t\in L^2_{\rm loc}$.
See also \cite{LSing} for the singular case and \cite{LObs,KN}
for the time derivative and gradient regularity in parabolic
obstacle problems. Frehse--Schwarzacher \cite{FS} obtained
fractional differentiability estimates for $u_t$ in space and
time for a class of degenerate parabolic systems.

Since $u_t=\operatorname{div}(|Du|^{p-2}Du)$, one can also obtain
a local $L^2$-estimate for $u_t$ by estimating the spatial
derivatives of $|Du|^{p-2}Du$ in $L^2$, as in
\cite[Corollary~2.5]{FPS}. For second-order estimates for the
Cauchy--Dirichlet problem, see \cite{CM}. Related Sobolev estimates for the normalized equation and for
more general parabolic equations were obtained in
\cite{HL,DPZZ,FPS23,FPS2} under various restrictions on the
exponents.

By the Bernstein technique and an approximation argument,
Lee--Lian--Yun--Zhang \cite[Theorem~1.1]{LLYZ} proved the interior
estimate
\begin{equation*}
    \|u_t\|_{L^\infty(Q_{1/2})}
    \le C\bigl(n,p,\|u\|_{L^\infty(Q_1)}\bigr).
\end{equation*}
In particular, no assumption on the initial or lateral boundary
data is needed. For the normalized parabolic $p$-Laplace equation,
Lee--Yun \cite{LYnorm} obtained the local boundedness of $u_t$
for all $1<p<\infty$.

It is interesting to compare these results with those for the
parabolic fractional $p$-Laplace equation of order $s\in(0,1)$.
For H\"older estimates in space and time, we refer to
\cite{BLS,LiaoF,GLT}. For $p>2$, Jesus--Sobral--Urbano \cite{JSU}
obtained Lipschitz continuity in time when $1<p(1-s)<2$.
Under a continuity assumption on the tail in time,
Giovagnoli--Jesus--Silvestre \cite[Theorem~1.2]{GJSfrac} proved
continuous differentiability in time when $1\le p(1-s)<2$.

\subsubsection*{The elliptic $C^{p'}$-regularity conjecture}
Once $u_t$ is known to be locally bounded, we may regard
$u(\cdot,t)$ as a solution of the elliptic equation
$\Delta_p u=u_t$ with a bounded right-hand side for almost every
$t$. In this way, Lee--Lian--Yun--Zhang \cite{LLYZ} reduced the
problem of finding the optimal H\"older exponent of $Du$ in $x$
to the elliptic $C^{p'}$-regularity conjecture.

For the local H\"older continuity of the gradient of $p$-harmonic
functions and of solutions to more general quasilinear equations,
we refer to \cite{EUr,EUh,EEv,ELe} and \cite{EDiB,ETo,EAZ,ETei},
respectively. In the plane, Iwaniec--Manfredi \cite{EIM} determined
the optimal H\"older exponent of the gradient of a $p$-harmonic
function. For the $p$-Poisson equation with a bounded right-hand
side, Lindgren--Lindqvist \cite{ELL} obtained every exponent less
than $p'-1$. Ara\'ujo--Teixeira--Urbano \cite{ATU} then obtained
the exponent $p'-1$, using an estimate due to
Baernstein--Kovalev \cite{EBK}. See also \cite{EDS} for another proof.

In higher dimensions, the conjecture was proved under radial
symmetry in \cite{EATU} and under axial symmetry in \cite{EOh}.
Without any symmetry assumption, Lee--Lee \cite{LL} proved the
conjecture for $p$ sufficiently close to $2$ and Ma--Wang--Zhu
\cite{MWZ} for $p$ sufficiently large. For related estimates
near $p=2$, we refer to \cite{EPRS,EOhNear}. See also
\cite{ESTU,EBDN} for quantitative estimates for $p$-harmonic functions.

It was observed in \cite{ATU,EATU} that the conjecture follows
from a uniform H\"older estimate for the gradient of $p$-harmonic
functions with some exponent strictly larger than $p'-1$.
Ma--Wang--Zhu \cite{EMWZ} proved the converse.
Recently, Lee--Oh \cite[Theorems~1.1 and~1.2]{LO} proved both
estimates for all $n\ge2$ and $p>2$. See also
\cite[Theorems~1 and~2]{EHexagon} for the same results in arbitrary
dimensions and Lee \cite{ELee34} for dimensions three and four.

It follows from \cite[Theorem~1.1]{LO}, \cite[Theorem~1.2]{LLYZ}
and the example in \eqref{eq:drift} that the optimal H\"older
exponent of $Du$ in $x$ for solutions to \eqref{eq:p} is $p'-1$.

In \cite{LLYZ}, the estimate for $u_t$ led to the regularity of
$Du$. In the present paper, we use the regularity of $Du$ in turn
to estimate the oscillation of $u_t$. In fact, the strict inequality in
\cite[Theorem~1.2]{LO} allows us to keep the gradient of the
rescaled solution uniformly bounded throughout the iteration
(see Lemma~\ref{camp}).
\subsection{Strategy of the proof}
Let us explain the main difficulty in proving Theorem~\ref{main}.
Differentiating \eqref{eq:p} formally with respect to $t$, we have
\begin{equation*}
 (u_t)_t=\operatorname{div}\left(|Du|^{p-2}D u_t+
         (p-2)|Du|^{p-4}(Du\cdot D u_t)Du\right).
\end{equation*}
For any $\xi\in\mathbb{R}^n$, we have
\begin{equation*}
 |Du|^{p-2}|\xi|^2
 \le |Du|^{p-2}|\xi|^2+(p-2)|Du|^{p-4}(Du\cdot\xi)^2
 \le(p-1)|Du|^{p-2}|\xi|^2 .
\end{equation*}
Thus the linearized equation degenerates where $Du$ vanishes. The terms
involving $|Du|^{p-4}$ are understood by continuity at $Du=0$.
In particular, the usual energy estimate for $(u_t-k)_+$ gives an
$L^2$-estimate of $D(u_t-k)_+$ with the weight $|Du|^{p-2}$. Hence,
we cannot apply the parabolic Sobolev inequality directly to $(u_t-k)_+$.

To overcome this difficulty, we observe that $u_t$ and $u_{x_i}$,
$i=1,\ldots,n$, satisfy the same linearized equation. By using the
equations for these $n+1$ functions together, we derive an unweighted
$L^2$-estimate of $D\bigl(|Du|^{p/2}(u_t-k)_+Z\bigr)$, where $Z$ is
a cut-off function. Applying the parabolic Sobolev inequality
to $|Du|^{p/2}(u_t-k)_+Z$ and using \eqref{eq:p} once again, we can
estimate
\begin{equation*}
 \left|\int_{t_1}^{t_2} \int_B
        u_t (u_t-k)_+^2 Z^2\,dx\,dt\right|
\end{equation*}
in terms of the integral of $(u_t-k)_+^2$ against the cut-off
terms, with an additional factor $|\{(u_t-k)_+Z\ne0\}|^{1/(n+2)}$
as in \eqref{signed}. We justify this calculation by considering
regularized solutions in Section~\ref{sec:energy}.

For $k>0$, we have $u_t(u_t-k)_+^2\ge k(u_t-k)_+^2$.
The difficulty in estimating the negative part is that $u_t$ may
change sign on $\{u_t<k\}$. Suppose that, after normalization,
the measure of $\{u_t<k\}$ is sufficiently small.
Using the boundedness of $u_t$ and the Lipschitz continuity of $u$ in
$x$, we can choose $h>0$ so that
$(u(x,t)-u(x,t-h))/h$ has a positive lower bound in a smaller
cylinder. Thus, it suffices to estimate the error arising from
replacing the first factor $u_t$ in the integrand by this difference
quotient. For this purpose, we integrate \eqref{eq:p} from $t-h$ to
$t$ and use the H\"older continuity of $Du$ in $t$. An important
observation here is that for a regularized solution $u^\varepsilon$ and
$0<\kappa<k$, the gradient of $\min\{(k-u_t^\varepsilon)_+,k-\kappa\}$
vanishes almost everywhere outside $\{\kappa<u_t^\varepsilon<k\}$.
On this set, $u_t^\varepsilon$ is bounded away from zero, which allows us
to use \eqref{inv} in estimating the error even when $u_t$ changes sign (see Lemmas~\ref{gain} and \ref{positive}).

In the usual oscillation argument, one subtracts the infimum of
the solution in a given cylinder. If we subtract a nonzero constant from
$u_t$, the linearized equation is unchanged, but we lose the
identity $u_t=\Delta_p u$ used in deriving \eqref{signed}.
For this reason, we distinguish two cases in
Proposition~\ref{alternative}. As long as
$u_t$ is not bounded away from zero with a fixed sign, we decrease
the upper bound for $|u_t|$. Once $u_t$ has a fixed sign and is
bounded away from zero, we keep this upper bound fixed and decrease
the oscillation of $u_t$. If at some step the gradient of the rescaled
solution is sufficiently large at the origin, we finish the proof by
applying the interior H\"older estimate for uniformly parabolic equations.
\subsection{Organization of the paper}
In Section~\ref{sec:ell}, we introduce the notation and the definition
of weak solutions and derive some preliminary estimates. Section~\ref{sec:energy}
is devoted to the energy estimates for the regularized solutions and
the passage to the limit. In Section~\ref{sec:one}, we prove
Proposition~\ref{alternative}, which is the main ingredient in the
iteration argument in Section~\ref{sec:iteration}. In
Section~\ref{sec:profiles}, we prove Corollary~\ref{cor:timegradient}
and Proposition~\ref{prop:profiles}. Finally, in Section~\ref{sec:wave},
we construct the travelling wave in Proposition~\ref{wave}.
%
%
\section{Preliminaries}\label{sec:ell}

We first introduce our notation and recall the definition of weak
solutions to \eqref{eq:p}. We then collect the estimates for $u_t$
and $Du$ needed in the proof of Theorem~\ref{main}.
\subsection*{Notation}
\begin{itemize}[leftmargin=1.65em,itemsep=3pt]
	\item We denote by $D$ and $D^2$ the gradient and the Hessian with respect to $x$, respectively.

	\item We use the Euclidean norm for vectors and the Frobenius norm for matrices, i.e.,
	\begin{equation*}
		\|D^2w\|^2=\sum_{i,j=1}^n|w_{x_ix_j}|^2.
	\end{equation*}

	\item We denote by $e_1$ the first standard basis vector of $\mathbb{R}^n$ and
by $\mathrm{Id}_n=(\delta_{ij})$ the $n\times n$ identity matrix.

	\item We denote by $p'=p/(p-1)$ the H\"older conjugate of $p$.
	Note that
	\begin{equation*}
		p'-1=\frac{1}{p-1}\quad \text{and} \quad 2-p'=\frac{p-2}{p-1}.
	\end{equation*}

	\item For $x_0\in\mathbb{R}^n$ and $r>0$, we set $B_r(x_0)\coloneqq\{x\in\mathbb{R}^n:|x-x_0|<r\}$ and $B_r\coloneqq B_r(0)$.

	\item For a ball $B\subset\mathbb{R}^n$ and $t_1<t_2$, the parabolic boundary of $B\times(t_1,t_2]$ is given by
	\begin{equation*}
		\partial_p (B\times(t_1,t_2] ) =(\overline B\times\{t_1\})\cup(\partial B\times(t_1,t_2]).
	\end{equation*}

	\item For $(x_0,t_0)\in\mathbb{R}^n\times\mathbb{R}$, $r>0$ and $A>0$, we set
	\begin{align}
 		Q_r(x_0,t_0)  &\coloneqq B_r(x_0)\times(t_0-r^2,t_0],\notag\\
 		\mathcal{Q}_r^A(x_0,t_0) &\coloneqq B_r(x_0)\times \left(t_0-\frac{r^{p'}}{A^{2-p'}}, t_0\right], \notag\\
		\mathcal{Q}_r[u_t](x_0,t_0) &\coloneqq B_r(x_0)\times \left(t_0-\frac{cr^{p'}}{(|u_t(x_0,t_0)|+r^\alpha)^{2-p'}},  t_0\right].\label{eq:hatQ}
\end{align}
Here $c$ and $\alpha$ are the constants in Theorem~\ref{intrinsic}. For simplicity, we write
\begin{equation*}
	Q_r=Q_r(0,0),\quad
	\mathcal{Q}_r^A=\mathcal{Q}_r^A(0,0),\quad
	\mathcal{Q}_r[u_t]=\mathcal{Q}_r[u_t](0,0).
\end{equation*}

	\item We denote by $|E|$ the Lebesgue measure of a measurable set $E$ in $\mathbb{R}^n$ or $\mathbb{R}^{n+1}$. For a fixed $t$, we write
$B_R\cap\{w>k\}=\{x\in B_R:w(x,t)>k\}$. The essential oscillation of $w$ in $E$ is defined by
	\begin{equation*}
		\osc_E w\coloneqq \esup_E w-\einf_E w .
	\end{equation*}
For a continuous function on a ball or a cylinder, this coincides with the usual oscillation. For $E\subset\mathbb{R}^n$ and $\sigma\in(0,1]$,
we set
\begin{equation*}
	[w]_{C^\sigma(E)} \coloneqq \sup_{\substack{x,y\in E\\x\ne y}} \frac{|w(x)-w(y)|}{|x-y|^\sigma}.
\end{equation*}

	\item For $k\in\mathbb{R}$, the positive and negative parts of $w-k$ are given by
	\begin{equation*}
		(w-k)_+\coloneqq\max\{w-k,0\} \quad\text{and}\quad
		(w-k)_-\coloneqq\max\{k-w,0\}=(k-w)_+ .
	\end{equation*}
An estimate involving $(w-k)_\pm$ holds for each choice of the sign, with the same sign on both sides of the estimate.

	\item For $h>0$, we define the time difference quotients by
	\begin{equation*}
		D_h^+w(x,t)\coloneqq\frac{w(x,t+h)-w(x,t)}{h}\quad\text{and}\quad
		D_h^-w(x,t)\coloneqq\frac{w(x,t)-w(x,t-h)}{h},
	\end{equation*}
whenever the corresponding points belong to the domain of $w$.
\end{itemize}
We denote by $C$ a positive constant which may vary from line to line.
\subsection{Weak solutions}
Let $\Omega\subset\mathbb{R}^n$ be an open set and $I\subset\mathbb{R}$ be an interval with nonempty interior.
We denote by $I^\circ$ the interior of $I$.
\begin{definition}
We say that $u$ is a weak solution to \eqref{eq:p} in $\Omega\times I$ if
\begin{equation*}
	u\in C_{\rm loc}\bigl(I;L^2_{\rm loc}(\Omega)\bigr) \cap L^p_{\rm loc}\bigl(I;W^{1,p}_{\rm loc}(\Omega)\bigr)
\end{equation*}
and if, for every $\varphi\in C_c^\infty(\Omega\times I^\circ)$, we have
\begin{equation*}
	\int_I \int_\Omega (-u\,\partial_t\varphi+|Du|^{p-2}Du\cdot D\varphi )\,dx\,dt=0 .
\end{equation*}
\end{definition}

In what follows, we take $u$ to be continuous, modifying it on a set of measure zero if necessary.
Until we prove Theorem~\ref{main}, $u_t$ denotes the weak time derivative of $u$, and inequalities involving $u_t$ are understood to hold almost everywhere.
\subsection{Estimates for the time derivative and the gradient}

It suffices to consider $n\ge2$. Indeed, if $n=1$, then
$U(x_1,x_2,t)=u(x_1,t)$ is a weak solution to \eqref{eq:p} in
two space dimensions with $DU=(u_{x_1},0)$, as can be seen by
integrating the test function with respect to $x_2$ first.
The estimates for $u$ follow by taking $x_2=0$.

\subsubsection*{Local boundedness of $u_t$ and $Du$}
Let $u$ be as in Theorem~\ref{main}. By \cite{DiB}, $u$ is continuous in $B_1\times(-1,0)$ and hence is also a viscosity solution to \eqref{eq:p} by \cite[Corollary~4.5]{JLM}.
It follows from \cite[Theorem~1.1]{LLYZ} and the interior gradient estimates in \cite{DiB,DF} that
\begin{equation}\label{basic}
	\|u_t\|_{L^\infty(Q_{3/4})} +\|Du\|_{L^\infty(Q_{3/4})}\le M_1,
\end{equation}
where $M_1\ge1$ depends only on $n$, $p$ and $M_0$.

\subsubsection*{Elliptic estimates at fixed times}
Let $w$ be a weak solution to $\Delta_p w=f$ in $B_{2r}$ with $\|f\|_{L^\infty(B_{2r})}\le A$. By subtracting the average of $w$ over $B_{2r}$ and applying the estimate of Lee--Oh \cite[Theorem~1.1]{LO} after rescaling, we obtain
\begin{equation}\label{lip}
	\sup_{B_r}|Dw|+r^{p'-1}[Dw]_{C^{p'-1}(B_r)} \le C\left(\frac{\osc_{B_{2r}}w}{r}+(Ar)^{p'-1}\right),
\end{equation}
where $C>0$ depends only on $n$ and $p$.

Let $u$ be a locally bounded weak solution to \eqref{eq:p} in $B\times I$ with $|u_t|\le A$. Taking test functions of the form $\psi(x)\eta(t)$ in the weak formulation, we obtain
\begin{equation*}
	\int_B |Du(x,t)|^{p-2}Du(x,t)\cdot D\psi(x)\,dx =-\int_B u_t(x,t)\psi(x)\,dx
\end{equation*}
for almost every $t\in I$ and every $\psi\in C_c^\infty(B)$.
By first taking a countable dense family of test functions on each
ball in a compact exhaustion of $B$, we may choose the exceptional
set of times independently of $\psi$. By density, the identity also
holds for every compactly supported $\psi\in W^{1,p}(B)$.

To treat the degenerate case in Section~\ref{sec:iteration}, we apply Lemma~\ref{camp} at the terminal time of a rescaled cylinder.
We therefore need to show that
\begin{equation*}
	\|\Delta_p u(\cdot,t)\|_{L^\infty(B)}\le A \quad \text{for every }t\in I .
\end{equation*}

Fix $t\in I$ and choose $t_j\to t$ such that the above identity holds at $t_j$ and $\|u_t(\cdot,t_j)\|_{L^\infty(B)}\le A$.
By the local boundedness of $u$ and \eqref{lip}, the functions $u(\cdot,t_j)$ are uniformly bounded in $C^{1,p'-1}$ on every ball compactly contained in $B$. Since $u(\cdot,t_j)\to u(\cdot,t)$ in $L^2_{\rm loc}(B)$, the Arzel\`a--Ascoli theorem and the uniqueness of the limit give
\begin{equation*}
	u(\cdot,t_j)\to u(\cdot,t)\quad\text{in }C^1_{\rm loc}(B).
\end{equation*}
In the weak formulation at $t_j$, we bound the right-hand side
in absolute value by $A\|\psi\|_{L^1(B)}$. Passing to the limit
on the left-hand side, we obtain
\begin{equation*}
	\left|\int_B |Du(x,t)|^{p-2}Du(x,t)\cdot D\psi(x)\,dx\right| \le A\|\psi\|_{L^1(B)}
\end{equation*}
for every $\psi\in C_c^\infty(B)$. The desired bound follows by duality.

\subsubsection*{Integration in time}
Since $|u_t|\le A$ and $u\in C_{\rm loc}(I;L^2_{\rm loc}(B))$,
we have
\begin{equation*}
	u(\cdot,t)-u(\cdot,s)=\int_s^t u_t(\cdot,\tau)\,d\tau \quad\text{in }L^2_{\rm loc}(B)
\end{equation*}
for all $s,t\in I$. By continuity in $x$, it follows that
\begin{equation*}
	|u(x,t)-u(x,s)|\le A|t-s| \quad\text{for all }x\in B\text{ and }s,t\in I.
\end{equation*}

We will use the integral identity at a fixed $x$ for all $s,t\in I$.
Taking $s$ and $t$ first in a countable dense subset of $I$ and
then using continuity in time on both sides, we obtain, for almost
every $x\in B$,
\begin{equation*}
	u(x,t)-u(x,s)=\int_s^t u_t(x,\tau)\,d\tau \quad\text{for all }s,t\in I.
\end{equation*}

\subsubsection*{H\"older continuity of the gradient}
In Section~\ref{sec:iteration}, we rescale $u$ at each step to
obtain a solution $v$ in $Q_1$ with $|v_s|\le1$. In order to use
the same constants in the oscillation estimates, we also need a
bound for $|Dv|$ independent of the scale.

For the energy estimates in Section~\ref{sec:energy}, we pass
from $Q_1$ to $Q_2$ by a fixed rescaling which preserves the bound
for $|v_s|$ (see the proof of Proposition~\ref{alternative}).
We therefore consider a weak solution $V$ to \eqref{eq:p} in $Q_2$ satisfying
\begin{equation*}
	|DV|\le L\quad\text{and}\quad |V_t|\le1, \quad L\ge1.
\end{equation*}
Since $\|V-V(0,0)\|_{L^\infty(Q_2)}\le 2L+4$, it follows from \cite[Theorem~1.2]{LLYZ} and \cite[Theorem~1.1]{LO} that
\begin{equation}\label{timegrad}
	|DV(x,t)-DV(y,s)| \le C\left(|x-y|^{p'-1}+|t-s|^{\frac{1}{p}}\right)
\end{equation}
for all $(x,t),(y,s)\in Q_{3/2}$, where $C>0$ depends only on $n$, $p$ and $L$.
\subsection{An elliptic gradient estimate}
By Lee--Oh \cite[Theorem~1.2]{LO}, there exists an exponent
$\alpha_0=\alpha_0(p)\in(p'-1,1)$ such that
\begin{equation*}
	[Dg]_{C^{\alpha_0}(B_{1/2})} \le C(n,p)\|g\|_{L^\infty(B_1)}
\end{equation*}
for every bounded $p$-harmonic function $g$ in $B_1$.
If $Dg$ is bounded in $B_1$, then
$\|g-g(0)\|_{L^\infty(B_1)}\le\|Dg\|_{L^\infty(B_1)}$.
Applying the above estimate to $g-g(0)$, we obtain
\begin{equation}\label{eq:harmonic}
	[Dg]_{C^{\alpha_0}(B_{1/2})} \le C(n,p)\|Dg\|_{L^\infty(B_1)}.
\end{equation}

In Section~\ref{sec:iteration}, we will use the following
consequence of \eqref{eq:harmonic} to keep the gradient of the
rescaled solution uniformly bounded throughout the iteration.
The key point is that $\mu>p'-1$ in \eqref{RC}. Indeed, dividing
\eqref{RC} by $(r/R)^{p'-1}$, we see that the coefficient of
$\sup_{B_R}|Dw|$ is $C(r/R)^{\mu-(p'-1)}$, which tends to zero
as $r/R\to0$.
\begin{lemma}\label{camp}
Let $\mu=\frac12(\alpha_0+p'-1)$. Suppose that $w$ is a weak
solution to $\Delta_p w=f$ in $B_R$ with
$\|f\|_{L^\infty(B_R)}\le A$ and $\sup_{B_R}|Dw|<\infty$.
Then there exists a constant $C>0$ depending only on $n$ and $p$
such that for all $0<r\le R$,
\begin{equation}\label{RC}
	\sup_{B_r}|Dw|  \le C\left(|Dw(0)| +\left(\frac rR\right)^\mu\sup_{B_R}|Dw| +(Ar)^{p'-1}\right).
\end{equation}
\end{lemma}

\begin{proof}
Since $\mu<\alpha_0$, we may choose $\theta\in(0,1/4)$ so small
that $C(n,p)\theta^{\alpha_0}\le\theta^\mu/4$, where $C(n,p)$
is the constant in \eqref{eq:harmonic}.

We first claim that there exists $\varepsilon_0=\varepsilon_0(n,p)>0$
such that if $\Delta_p w=f$ in $B_1$ with
\begin{equation*}
	\sup_{B_1}|Dw|\le1 \quad\text{and}\quad
	\|f\|_{L^\infty(B_1)}\le\varepsilon_0,
\end{equation*}
then
\begin{equation*}
	\sup_{B_\theta}|Dw|\le |Dw(0)|+\frac{\theta^\mu}{2}.
\end{equation*}

Suppose, on the contrary, that the claim is false. Then, after
subtracting constants, we can find a sequence of weak solutions
$w_j$ in $B_1$ such that
\begin{equation*}
	w_j(0)=0,\quad \sup_{B_1}|Dw_j|\le1,\quad \|\Delta_p w_j\|_{L^\infty(B_1)}\to0,
\end{equation*}
but
\begin{equation*}
	\sup_{B_\theta}|Dw_j|>|Dw_j(0)|+\frac{\theta^\mu}{2}.
\end{equation*}
Since $\|w_j\|_{L^\infty(B_1)}\le1$, it follows from \eqref{lip}
and the Arzel\`a--Ascoli theorem that, up to a subsequence,
$w_j\to g$ in $C^1_{\rm loc}(B_1)$. Passing to the limit in the
weak formulation, we see that $g$ is $p$-harmonic in $B_1$.
Moreover, $\sup_{B_1}|Dg|\le1$ and
\begin{equation*}
	\sup_{B_\theta}|Dg|\ge |Dg(0)|+\frac{\theta^\mu}{2}.
\end{equation*}
On the other hand, by \eqref{eq:harmonic} and the choice of $\theta$,
we have
\begin{equation*}
	\sup_{B_\theta}|Dg|
	\le |Dg(0)|+C(n,p)\theta^{\alpha_0}
	\le |Dg(0)|+\frac{\theta^\mu}{4},
\end{equation*}
a contradiction.

Now fix $0<\rho\le R$ and suppose that $\sup_{B_\rho}|Dw|>0$.
If
\begin{equation*}
	\rho A\le\varepsilon_0\left(\sup_{B_\rho}|Dw|\right)^{p-1},
\end{equation*}
we apply the claim to the function
\begin{equation*}
	v(y)=\frac{w(\rho y)-w(0)}{\rho\sup_{B_\rho}|Dw|}.
\end{equation*}
Indeed, $\sup_{B_1}|Dv|=1$ and
\begin{equation*}
	\Delta_p v(y) =\frac{\rho f(\rho y)}{(\sup_{B_\rho}|Dw|)^{p-1}},
\end{equation*}
so that $\|\Delta_p v\|_{L^\infty(B_1)}\le\varepsilon_0$.
Scaling back, we obtain
\begin{equation*}
	\sup_{B_{\theta\rho}}|Dw| \le |Dw(0)|+\frac{\theta^\mu}{2}\sup_{B_\rho}|Dw|.
\end{equation*}
Otherwise,
\begin{equation*}
	\sup_{B_{\theta\rho}}|Dw|\le\sup_{B_\rho}|Dw| \le\left(\frac{\rho A}{\varepsilon_0}\right)^{p'-1}.
\end{equation*}
Combining the two cases, we obtain
\begin{equation*}
	\sup_{B_{\theta\rho}}|Dw| \le |Dw(0)|+\frac{\theta^\mu}{2}\sup_{B_\rho}|Dw| +C(A\rho)^{p'-1},
\end{equation*}
which also holds when $Dw=0$ in $B_\rho$.

Iterating this inequality with $\rho=R,\theta R,\ldots,\theta^{m-1}R$,
we have
\begin{align*}
	\sup_{B_{\theta^mR}}|Dw| &\le \left(\frac{\theta^\mu}{2}\right)^m\sup_{B_R}|Dw| +\frac{|Dw(0)|}{1-\theta^\mu/2}\\
	&\quad+C(AR)^{p'-1}\theta^{(m-1)(p'-1)} \sum_{i=0}^{m-1} \left(\frac{\theta^{\mu-(p'-1)}}{2}\right)^i.
\end{align*}
Since $\mu>p'-1$, the geometric sum is bounded by $2$.
Thus, for every integer $m\ge0$,
\begin{equation*}
	\sup_{B_{\theta^mR}}|Dw| \le C\left(|Dw(0)|+\theta^{m\mu}\sup_{B_R}|Dw| +(A\theta^mR)^{p'-1}\right).
\end{equation*}
Here we have absorbed $\theta^{-(p'-1)}$ into $C$, and the case
$m=0$ is immediate. For any $0<r\le R$, choose $m\ge0$ such that
$\theta^{m+1}R<r\le\theta^mR$. Since $B_r\subset B_{\theta^mR}$
and $\theta^mR<r/\theta$, we obtain \eqref{RC}.
\end{proof}
\subsection{Scaling}
Let us explain how the normalization of $u_t$ in
Section~\ref{sec:iteration} determines the time scale in
$\mathcal{Q}_r^A(x_0,t_0)$. Let $r,A,h>0$ and suppose that
$u$ is a locally bounded weak solution to \eqref{eq:p} in
$B_r(x_0)\times(t_0-h,t_0]$ with $|u_t|\le A$. Set
\begin{equation*}
	v(y,s)=\frac{u(x_0+ry,t_0+hs)-u(x_0,t_0)}{Ah}, \quad (y,s)\in Q_1.
\end{equation*}
Dividing by $Ah$ gives $|v_s|\le1$. It remains to choose $h$
so that $v$ satisfies \eqref{eq:p} in $Q_1$.

For $\varphi\in C_c^\infty(B_1\times(-1,0))$, define $\psi$ by
$\psi(x_0+ry,t_0+hs)=\varphi(y,s)$. Taking $\psi$ as a test
function in \eqref{eq:p} and changing variables, we obtain
\begin{equation*}
	\iint_{Q_1}\left(-v\,\partial_s\varphi +\frac{A^{p-2}h^{p-1}}{r^p} |D_yv|^{p-2}D_yv\cdot D_y\varphi\right)\,dy\,ds=0.
\end{equation*}
Equating the coefficient of the second term to $1$, we obtain
\begin{equation*}
	h=r^{\frac{p}{p-1}}A^{\frac{2-p}{p-1}}=r^{p'}A^{p'-2}.
\end{equation*}
With this choice of $h$, the original cylinder is
$\mathcal{Q}_r^A(x_0,t_0)$ and $v$ is a weak solution to
\eqref{eq:p} in $Q_1$. Since $Ah=r^{p'}A^{p'-1}$, at the
corresponding points we have
\begin{equation}\label{scale}
	D_yv=\frac{D_xu}{(Ar)^{p'-1}},\quad
	v_s=\frac{u_t}{A},\quad
	|D_yv|^{p-2}D_yv=\frac{|D_xu|^{p-2}D_xu}{Ar}.
\end{equation}
In particular, the term $(Ar)^{p'-1}$ in \eqref{RC} contributes
only a constant to the estimate for $D_yv$.
%
%
\section{Energy estimates for the time derivative}\label{sec:energy}
Throughout this section and Section~\ref{sec:one}, let $V$ be
a weak solution to \eqref{eq:p} in $Q_2$ with
\begin{equation*}
  |DV|\le L,\quad |V_t|\le1,\quad L\ge1.
\end{equation*}
Since $V$ is Lipschitz continuous in $x$ and $t$, we may extend
it continuously to $\overline{Q}_2$. Subtracting $V(0,0)$, we may
assume that $\|V\|_\infty\le 2L+4$. Unless otherwise stated, $C>0$ denotes
a constant depending only on $n$, $p$ and $L$.
\subsection{Approximation by smooth solutions}
For $\varepsilon\in(0,1)$, let $V^\varepsilon$ be the solution to the regularized
Cauchy--Dirichlet problem
\begin{equation*}
\left\{\begin{aligned}
    V_t^\varepsilon&=\operatorname{div}\big((\varepsilon^2+|DV^\varepsilon|^2)^{(p-2)/2}DV^\varepsilon\big)
        &&\text{in }Q_2,\\
    V^\varepsilon&=V &&\text{on }\partial_p Q_2.
\end{aligned}\right.
\end{equation*}
Here and in the sequel, we write $V_t^\varepsilon=\partial_t V^\varepsilon$
and $V_{x_i}^\varepsilon=\partial_{x_i}V^\varepsilon$. The rescaling $V^\varepsilon(2x,4t)/2$ preserves the equation
and the value of $\varepsilon$. Thus, by
\cite[Lemma~2.5 and Theorem~2.6]{LLYZ}, the above problem admits
a smooth solution in $Q_2$ with a modulus of continuity on
$\overline{Q}_2$ independent of $\varepsilon$. Moreover,
the maximum principle implies that $|V^\varepsilon|\le 2L+4$.

We first show that $V^\varepsilon$ converges to $V$ uniformly in $Q_2$
as $\varepsilon\to0$. To this end, we observe that the Jacobian matrix of
$\xi\mapsto(\varepsilon^2+|\xi|^2)^{(p-2)/2}\xi$ is given by
\begin{equation*}
 (\varepsilon^2+|\xi|^2)^{(p-2)/2}
 \left(\mathrm{Id}_n+(p-2)\frac{\xi\otimes\xi}{\varepsilon^2+|\xi|^2}\right).
\end{equation*}
This matrix converges locally uniformly in $\mathbb{R}^n$ to the Jacobian
matrix of $\xi\mapsto|\xi|^{p-2}\xi$. Indeed, the convergence is
uniform on each compact subset of $\mathbb{R}^n\setminus\{0\}$, and the norms
of both matrices are bounded by $C\delta^{p-2}$ whenever
$|\xi|\le\delta$ and $\varepsilon\le\delta$. Since $p>2$, the assertion follows.
Hence, by the Arzel\`a--Ascoli theorem and the stability of viscosity
solutions applied to the equations in nondivergence form, any sequence
$\{V^{\varepsilon_j}\}$ with $\varepsilon_j\to0$ has a subsequence converging uniformly to
a viscosity solution to \eqref{eq:p} with boundary values $V$ on
$\partial_p Q_2$. By the comparison principle
\cite[Theorem~4.7]{JLM}, the limit coincides with $V$, which proves
the desired convergence.

To pass to the limit in the estimates for the truncations of
$V_t^\varepsilon$, we also need the strong convergence of
$V_t^\varepsilon$ to $V_t$.

\begin{lemma}\label{approx}
Let $V^\varepsilon$ be as above. Then we have
\begin{equation}\label{reg}
 |DV^\varepsilon|+|V_t^\varepsilon|\le C(n,p,L)\quad\text{on }Q_{3/2}.
\end{equation}
Moreover, as $\varepsilon\to0$,
\begin{equation}\label{strong}
 DV^\varepsilon\longrightarrow DV\ \text{in }L^p(Q_{5/4}),\quad
 V_t^\varepsilon\longrightarrow V_t\ \text{in }L^2(Q_{5/4}).
\end{equation}
\end{lemma}
\begin{proof}
Applying \cite[Lemma~2.4]{LLYZ} in cylinders of a fixed radius
contained in $Q_2$, we obtain $|DV^\varepsilon|\le b$ in $Q_{7/4}$ for some
$b=b(n,p,L)\ge1$. Fix $(x,t)\in Q_{3/2}$, let $r=1/8$ and set
\begin{equation*}
 W(y,s)=\frac{V^\varepsilon(x+ry,t+r^2 b^{2-p}s)}{rb}.
\end{equation*}
We observe that $W$ satisfies the regularized equation in $Q_1$ with
parameter $\varepsilon/b$ and $|DW|\le1$ in $Q_1$. Thus, it follows from
\cite[Lemma~3.1]{LLYZ} that $|W_s(0,0)|\le C(n,p)$. Scaling back,
we obtain \eqref{reg} since $V_t^\varepsilon(x,t)=b^{p-1}W_s(0,0)/r$.

We next prove \eqref{strong}. Let $\psi\in C_c^\infty(B_{3/2}\times(-9/4,0))$
be nonnegative. For almost every $t$, we subtract the equations for
$V^\varepsilon$ and $V$ and take $(V^\varepsilon-V)\psi$ as a test function.
Integrating in time and using \eqref{reg} together with the uniform
convergence of $V^\varepsilon$ to $V$, we see that the terms involving
$V_t^\varepsilon-V_t$ and $D\psi$ tend to zero. Since the regularized flux
converges uniformly on bounded sets to $\xi\mapsto|\xi|^{p-2}\xi$,
we obtain
\begin{equation*}
 \iint_{Q_{3/2}}\psi\big(|DV^\varepsilon|^{p-2}DV^\varepsilon-|DV|^{p-2}DV\big)
    \cdot(DV^\varepsilon-DV)\,dx\,dt\longrightarrow0.
\end{equation*}
By the monotonicity inequality for the $p$-Laplace operator, the
integrand is bounded from below by $2^{2-p}\psi|DV^\varepsilon-DV|^p$.
This implies the local strong convergence of $DV^\varepsilon$ to $DV$ in
$L^p$ for $t<0$.

On the other hand, $V_t^\varepsilon$ converges to $V_t$ in the sense of
distributions. Hence, by \eqref{reg} and a density argument,
$V_t^\varepsilon$ converges to $V_t$ in the weak$^*$ topology of $L^\infty(Q_{3/2})$.
To prove the second assertion in \eqref{strong}, we claim that
\begin{equation}\label{identity}
 \iint_{Q_{3/2}}\psi |V_t|^2\,dx\,dt
 =\iint_{Q_{3/2}}\frac{|DV|^p}{p}\psi_t\,dx\,dt
 -\iint_{Q_{3/2}} V_t |DV|^{p-2}DV\cdot D\psi\,dx\,dt.
\end{equation}
For small $h>0$, we test the equation for $V(\cdot,t)$ with
$\psi D_h^\pm V$ for almost every $t$, as justified in
Section~\ref{sec:ell}. Integrating in time, we have
\begin{align*}
 &\iint_{Q_{3/2}}\psi V_t D_h^\pm V\,dx\,dt
 +\iint_{Q_{3/2}}D_h^\pm V |DV|^{p-2}DV\cdot D\psi\,dx\,dt\\
 &\quad=-\iint_{Q_{3/2}}\psi |DV|^{p-2}DV\cdot D(D_h^\pm V)\,dx\,dt.
\end{align*}
By the convexity of $\xi\mapsto|\xi|^p/p$, we observe that
\begin{align*}
 |DV|^{p-2}DV\cdot D(D_h^+ V)&\le D_h^+\left(\frac{|DV|^p}{p}\right),\\
 |DV|^{p-2}DV\cdot D(D_h^- V)&\ge D_h^-\left(\frac{|DV|^p}{p}\right).
\end{align*}
Since translations are continuous in $L^2$, both $D_h^+V$ and
$D_h^-V$ converge to $V_t$ in $L^2$ on the support of $\psi$ as
$h\to0$. Moreover, by a change of variables, we have
\begin{equation*}
 -\iint_{Q_{3/2}}\psi D_h^\pm\left(\frac{|DV|^p}{p}\right)\,dx\,dt
 \longrightarrow \iint_{Q_{3/2}}\frac{|DV|^p}{p}\psi_t\,dx\,dt .
\end{equation*}
Since $\psi\ge0$, letting $h\to0$ gives the inequality $\ge$
in \eqref{identity} for $D_h^+V$ and the reverse inequality for
$D_h^-V$. In this way we obtain \eqref{identity} without taking
any spatial derivative of $V_t$.

For $V^\varepsilon$, we multiply the regularized equation by $\psi V_t^\varepsilon$
and integrate by parts to obtain
\begin{align*}
 \iint_{Q_{3/2}}\psi |V_t^\varepsilon|^2\,dx\,dt
 &=\iint_{Q_{3/2}}\frac{(\varepsilon^2+|DV^\varepsilon|^2)^{p/2}-\varepsilon^p}{p}
       \psi_t\,dx\,dt\\
 &\quad-\iint_{Q_{3/2}}V_t^\varepsilon(\varepsilon^2+|DV^\varepsilon|^2)^{(p-2)/2}
          DV^\varepsilon\cdot D\psi\,dx\,dt.
\end{align*}
By the strong convergence of $DV^\varepsilon$ proved above and \eqref{reg},
both the energy density and the flux on the right-hand side converge
strongly in $L^1$ on the support of $\psi$. Indeed, as functions of
the gradient, they converge uniformly on bounded sets and their
limits are Lipschitz continuous on such sets. Thus, using the
weak$^*$ convergence of $V_t^\varepsilon$ in the last integral and recalling
\eqref{identity}, we obtain
\begin{equation*}
 \iint_{Q_{3/2}}\psi |V_t^\varepsilon|^2\,dx\,dt
 \longrightarrow\iint_{Q_{3/2}}\psi |V_t|^2\,dx\,dt,\quad
 \iint_{Q_{3/2}}\psi |V_t^\varepsilon-V_t|^2\,dx\,dt\longrightarrow0 .
\end{equation*}
Finally, the integrals of $|DV^\varepsilon-DV|^p$ and $|V_t^\varepsilon-V_t|^2$
over $B_{5/4}\times(-h,0]$ are bounded by $Ch$ independently of
$\varepsilon$ by \eqref{reg}. Choosing $\psi=1$ on
$B_{5/4}\times[-25/16,-h]$ and then letting $h\to0$, we obtain
\eqref{strong}.
\end{proof}

In what follows, we take a subsequence, still denoted by $V^\varepsilon$,
such that $DV^\varepsilon\to DV$ and $V_t^\varepsilon\to V_t$ almost everywhere
in $Q_{5/4}$.
\subsection{Uniform energy estimates for the regularized solutions}
For the remainder of this section, let $B\times(t_1,t_2]\subset Q_1$
and let $Z$ be a Lipschitz continuous cut-off function satisfying
$0\le Z\le1$. We assume that $Z$ has compact support in $B$ in the
spatial variables and vanishes near $t=t_1$.
We use the same sign on both sides of each estimate involving
$(V_t^\varepsilon-k)_\pm$.
\begin{lemma}\label{product}
For any $k\in\mathbb{R}$, we have
\begin{equation}\label{combined}
\begin{aligned}
 &\sup_{t_1<t\le t_2}\int_B(V_t^\varepsilon-k)_\pm^2 Z^2\,dx\\
 &\quad+\int_{t_1}^{t_2} \int_B(\varepsilon^2+|DV^\varepsilon|^2)^{(p-2)/2}
   \big(|D(V_t^\varepsilon-k)_\pm|^2
       +(V_t^\varepsilon-k)_\pm^2\|D^2V^\varepsilon\|^2\big)Z^2\,dx\,dt\\
 &\quad\le C\int_{t_1}^{t_2} \int_B (V_t^\varepsilon-k)_\pm^2
            \big(Z^2+|\partial_t(Z^2)|+|DZ|^2\big)\,dx\,dt.
\end{aligned}
\end{equation}
Moreover, we have
\begin{equation}\label{inv}
\begin{aligned}
 &\iint_{Q_1}\frac{|V_t^\varepsilon|^2}{(\varepsilon^2+|DV^\varepsilon|^2)^{(p-2)/2}}\,dx\,dt\le C,\\
 &\int_{t_1}^{t_2} \int_B\frac{|V_t^\varepsilon|^2(V_t^\varepsilon-k)_\pm^2 Z^2}
                  {(\varepsilon^2+|DV^\varepsilon|^2)^{(p-2)/2}}\,dx\,dt\\
 &\quad\le C\int_{t_1}^{t_2} \int_B(V_t^\varepsilon-k)_\pm^2
            \big(Z^2+|\partial_t(Z^2)|+|DZ|^2\big)\,dx\,dt.
\end{aligned}
\end{equation}
Here the constant $C>0$ is independent of $\varepsilon$, $k$ and
$B\times(t_1,t_2]$.
\end{lemma}
\begin{proof}
Differentiating the regularized equation with respect to $t$ and
$x_\ell$, $\ell=1,\ldots,n$, we observe that $V_t^\varepsilon$ and
$V_{x_\ell}^\varepsilon$ satisfy the same linear equation
\begin{equation*}
 w_t=\sum_{i,j=1}^n\partial_{x_i}(a_{\varepsilon}^{ij}\,\partial_{x_j}w),
 \quad
 a_{\varepsilon}^{ij}=(\varepsilon^2+|DV^\varepsilon|^2)^{(p-2)/2}
   \left(\delta_{ij}+(p-2)\frac{V_{x_i}^\varepsilon V_{x_j}^\varepsilon}
                                    {\varepsilon^2+|DV^\varepsilon|^2}\right).
\end{equation*}
In this proof we sum over repeated indices $i,j,\ell=1,\ldots,n$. Note that for any $\xi\in\mathbb{R}^n$, we have
\begin{equation*}
 (\varepsilon^2+|DV^\varepsilon|^2)^{(p-2)/2}|\xi|^2
 \le a_{\varepsilon}^{ij} \xi_i\xi_j
 \le (p-1)(\varepsilon^2+|DV^\varepsilon|^2)^{(p-2)/2}|\xi|^2 .
\end{equation*}
Let $L_*$ be the upper bound for $|DV^\varepsilon|$ given in \eqref{reg}.
In order to estimate the terms involving both $D(V_t^\varepsilon-k)_\pm$
and $D^2V^\varepsilon$ in \eqref{combined}, we multiply $(V_t^\varepsilon-k)_\pm^2$
by $(1+8L_*^2+|DV^\varepsilon|^2)/2$. It follows from a direct calculation that
\begin{align*}
 &\big(\partial_t-\partial_{x_i}(a_{\varepsilon}^{ij}\partial_{x_j})\big)
 \left[\frac{1+8L_*^2+|DV^\varepsilon|^2}{2}(V_t^\varepsilon-k)_\pm^2\right]\\
 &\quad=-(V_t^\varepsilon-k)_\pm^2 a_{\varepsilon}^{ij}
                V_{x_i x_\ell}^\varepsilon V_{x_j x_\ell}^\varepsilon\\
 &\qquad-(1+8L_*^2+|DV^\varepsilon|^2)a_{\varepsilon}^{ij}
       \partial_{x_i}(V_t^\varepsilon-k)_\pm\,\partial_{x_j}(V_t^\varepsilon-k)_\pm\\
 &\qquad-4(V_t^\varepsilon-k)_\pm V_{x_\ell}^\varepsilon a_{\varepsilon}^{ij}
                  V_{x_i x_\ell}^\varepsilon\,\partial_{x_j}(V_t^\varepsilon-k)_\pm .
\end{align*}
Since the squares of the positive and negative parts are
$C^{1,1}$ functions of $V_t^\varepsilon$, the above equality holds in the
weak sense. Applying the Cauchy--Schwarz inequality for the positive
definite matrix $(a_{\varepsilon}^{ij})$ and Young's inequality, we estimate
the absolute value of the last term by
\begin{align*}
 &\tfrac12(V_t^\varepsilon-k)_\pm^2 a_{\varepsilon}^{ij}
                       V_{x_i x_\ell}^\varepsilon V_{x_j x_\ell}^\varepsilon\\
 &\quad+8|DV^\varepsilon|^2 a_{\varepsilon}^{ij}
       \partial_{x_i}(V_t^\varepsilon-k)_\pm\,\partial_{x_j}(V_t^\varepsilon-k)_\pm .
\end{align*}
Since $1+8L_*^2-7|DV^\varepsilon|^2\ge1$, we can absorb the
mixed term into the first two terms, retaining coefficients of
at least $1/2$ and $1$, respectively.

We now multiply the resulting inequality by $Z^2$ and integrate by
parts over $B\times(t_1,\tau]$ for $\tau\in(t_1,t_2]$. For the term
involving $DZ$, we have
\begin{align*}
 &2Z\left|a_{\varepsilon}^{ij} \partial_{x_i}Z\,
       \partial_{x_j}\left[\frac{1+8L_*^2+|DV^\varepsilon|^2}{2}
                          (V_t^\varepsilon-k)_\pm^2\right]\right|\\
 &\quad\le\tfrac14(\varepsilon^2+|DV^\varepsilon|^2)^{(p-2)/2}Z^2
      \big((V_t^\varepsilon-k)_\pm^2\|D^2V^\varepsilon\|^2+|D(V_t^\varepsilon-k)_\pm|^2\big)
           +C(V_t^\varepsilon-k)_\pm^2|DZ|^2 .
\end{align*}
Indeed, differentiating the first and second factors of the product
with respect to $x_j$, we obtain $V_{x_\ell}^\varepsilon V_{x_j x_\ell}^\varepsilon$
and $2(V_t^\varepsilon-k)_\pm\partial_{x_j}(V_t^\varepsilon-k)_\pm$, respectively.
The above estimate then follows from Young's inequality, the upper
bound for $(a_{\varepsilon}^{ij})$ and \eqref{reg}. Similarly, by \eqref{reg},
the term involving $\partial_t(Z^2)$ is bounded by
\begin{equation*}
 C\int_{t_1}^{t_2} \int_B(V_t^\varepsilon-k)_\pm^2|\partial_t(Z^2)|\,dx\,dt .
\end{equation*}
By the choice of $Z$, the boundary term at $t=t_1$ vanishes, whereas
the one at $t=\tau$ is bounded from below by
$\frac12\int_B(V_t^\varepsilon(x,\tau)-k)_\pm^2 Z(x,\tau)^2\,dx$.
Taking the supremum over $\tau\in(t_1,t_2]$ for this term and
choosing $\tau=t_2$ for the remaining integrals, we obtain
\eqref{combined}.

We next prove \eqref{inv}. Since
$V_t^\varepsilon=a_{\varepsilon}^{ij} V_{x_i x_j}^\varepsilon$, it follows from the upper
bound for $(a_{\varepsilon}^{ij})$ that
\begin{equation*}
 \frac{|V_t^\varepsilon|^2}{(\varepsilon^2+|DV^\varepsilon|^2)^{(p-2)/2}}
 \le n(p-1)^2(\varepsilon^2+|DV^\varepsilon|^2)^{(p-2)/2}\|D^2V^\varepsilon\|^2.
\end{equation*}
Multiplying both sides by $(V_t^\varepsilon-k)_\pm^2 Z^2$ and integrating,
we obtain the second inequality in \eqref{inv} by \eqref{combined}.
For the first inequality, let $\zeta$ be a cut-off function in
$Q_{5/4}$ such that $\zeta=1$ in $Q_1$. We multiply the equation for
$V_{x_\ell}^\varepsilon$ by $V_{x_\ell}^\varepsilon\zeta^2$, integrate by parts and
sum over $\ell$. Dropping the nonnegative term at $t=0$ and applying
Young's inequality to the terms involving $D\zeta$, we have
\begin{align*}
 &\iint_{Q_1}(\varepsilon^2+|DV^\varepsilon|^2)^{(p-2)/2}\|D^2V^\varepsilon\|^2\,dx\,dt\\
 &\quad\le C\iint_{Q_{5/4}} |DV^\varepsilon|^2
       \big(|\partial_t(\zeta^2)|+(\varepsilon^2+|DV^\varepsilon|^2)^{(p-2)/2}|D\zeta|^2\big)
       \,dx\,dt\le C
\end{align*}
by \eqref{reg}.
\end{proof}
\subsection{Estimates in terms of the measure of level sets}
We next derive two estimates from Lemma~\ref{product}. The first
one will be used when $V_t$ is bounded away from zero and has a
fixed sign on the level set under consideration. In the proof of
Lemma~\ref{positive}, however, $V_t$ may change sign on this set.
We therefore derive a second estimate in which we replace $V_t$
in the integral on the left-hand side by $D_h^-V$.
\begin{lemma}\label{gain}
Let $k\in\mathbb{R}$ and let $\phi$ be given in $B\times(t_1,t_2]$ by
\begin{equation*}
 \phi=Z(V_t-k)_\pm
 \quad\text{or}\quad
 \phi=Z\min\{(V_t-k)_\pm,b\},\quad b>0 .
\end{equation*}
Then, for either choice of sign, we have
\begin{equation}\label{signed}
\begin{aligned}
 \left|\int_{t_1}^{t_2} \int_B V_t\phi^2\,dx\,dt\right|
 &\le C|\{\phi\ne0\}|^{1/(n+2)}\\
 &\quad\times\int_{t_1}^{t_2} \int_B(V_t-k)_\pm^2
       \big(Z^2+|\partial_t(Z^2)|+|DZ|^2\big)\,dx\,dt .
\end{aligned}
\end{equation}
Here $|\{\phi\ne0\}|$ denotes the measure of the set of points
in $B\times(t_1,t_2]$ at which $\phi\ne0$.

Moreover, let $k>\kappa>0$ and set
$\phi=Z\min\{(k-V_t)_+,k-\kappa\}$. Suppose that $h>0$ satisfies
$(x,t-h)\in Q_{3/2}$ for all $(x,t)$ in the support of $Z$. Then
\begin{equation}\label{averaged}
\begin{aligned}
 &\left|\int_{t_1}^{t_2} \int_B\frac{V(x,t)-V(x,t-h)}{h}\,\phi^2\,dx\,dt\right|\\
 &\quad\le C_\kappa\big(|\{\phi\ne0\}|^{1/(n+2)}+h^{1/p}\big)\\
 &\qquad\times\int_{t_1}^{t_2} \int_B(k-V_t)_+^2
                 \big(Z^2+|\partial_t(Z^2)|+|DZ|^2\big)\,dx\,dt .
\end{aligned}
\end{equation}
\end{lemma}
\begin{proof}
We divide the proof into three steps.

\step{Step 1. An estimate for the product}
Let $\phi_\varepsilon$ be defined as $\phi$ with $V_t^\varepsilon$ in place of
$V_t$. We observe that the minimum of $(V_t^\varepsilon-k)_\pm$ and $b$
is bounded by $(V_t^\varepsilon-k)_\pm$ and that its gradient has norm at
most $|D(V_t^\varepsilon-k)_\pm|$ almost everywhere.
Hence, by \eqref{combined} and \eqref{reg}, we have
\begin{align*}
 &\int_{t_1}^{t_2} \int_B(\varepsilon^2+|DV^\varepsilon|^2)^{(p-2)/2}|D\phi_\varepsilon|^2\,dx\,dt\\
 &\quad\le C\int_{t_1}^{t_2} \int_B(V_t^\varepsilon-k)_\pm^2
              \big(Z^2+|\partial_t(Z^2)|+|DZ|^2\big)\,dx\,dt .
\end{align*}
In order to apply the parabolic Sobolev inequality, we consider
the product $(\varepsilon^2+|DV^\varepsilon|^2)^{p/4}\phi_\varepsilon$. By a direct
calculation and \eqref{reg}, we have
\begin{align*}
 \big|D\big((\varepsilon^2+|DV^\varepsilon|^2)^{p/4}\big)\big|
   &\le \tfrac p2(\varepsilon^2+|DV^\varepsilon|^2)^{(p-2)/4}\|D^2V^\varepsilon\|,\\
 (\varepsilon^2+|DV^\varepsilon|^2)^{p/2}
   &\le C(\varepsilon^2+|DV^\varepsilon|^2)^{(p-2)/2}.
\end{align*}
It then follows that
\begin{align*}
 &\big|D\big((\varepsilon^2+|DV^\varepsilon|^2)^{p/4}\phi_\varepsilon\big)\big|^2\\
 &\quad\le C(\varepsilon^2+|DV^\varepsilon|^2)^{(p-2)/2}
      \big((V_t^\varepsilon-k)_\pm^2 Z^2 \|D^2V^\varepsilon\|^2+|D\phi_\varepsilon|^2\big).
\end{align*}
Moreover, $(\varepsilon^2+|DV^\varepsilon|^2)^{p/4}\phi_\varepsilon\le C(V_t^\varepsilon-k)_\pm Z$.
Combining these estimates with \eqref{combined}, we obtain
\begin{align*}
 &\sup_{t_1<t\le t_2}\int_B(\varepsilon^2+|DV^\varepsilon|^2)^{p/2}\phi_\varepsilon^2\,dx\\
 &\quad+\int_{t_1}^{t_2} \int_B\big|D\big((\varepsilon^2+|DV^\varepsilon|^2)^{p/4}\phi_\varepsilon\big)\big|^2\,dx\,dt\\
 &\quad\le C\int_{t_1}^{t_2} \int_B(V_t^\varepsilon-k)_\pm^2
              \big(Z^2+|\partial_t(Z^2)|+|DZ|^2\big)\,dx\,dt .
\end{align*}
Since $\phi_\varepsilon$ vanishes on the lateral boundary, it follows from the
parabolic Sobolev inequality \cite[Ch.~I]{DiB} that the square of the
$L^{2(n+2)/n}(B\times(t_1,t_2])$ norm of the product is bounded by
a constant times the left-hand side. Moreover, by \eqref{reg} and
\eqref{strong}, we have
\begin{equation*}
 (\varepsilon^2+|DV^\varepsilon|^2)^{p/4}\phi_\varepsilon
       \longrightarrow |DV|^{p/2}\phi\quad\text{in }L^2(B\times(t_1,t_2]),
\end{equation*}
and the right-hand side converges to the corresponding integral
with $V_t$ in place of $V_t^\varepsilon$. By weak compactness in
$L^2((t_1,t_2);W^{1,2}_0(B))$, the weak limit of the gradients is
$D(|DV|^{p/2}\phi)$. Thus, by weak lower semicontinuity and Fatou's
lemma, we obtain
\begin{align*}
 &\int_{t_1}^{t_2} \int_B\big|D\big(|DV|^{p/2}\phi\big)\big|^2\,dx\,dt
 +\big\||DV|^{p/2}\phi\big\|_{L^{2(n+2)/n}(B\times(t_1,t_2])}^2\\
 &\quad\le C\int_{t_1}^{t_2} \int_B (V_t-k)_\pm^2
                 \big(Z^2+|\partial_t(Z^2)|+|DZ|^2\big)\,dx\,dt .
\end{align*}
Applying H\"older's inequality on $\{\phi\ne0\}$ and observing that
$1-n/(n+2)=2/(n+2)$, we arrive at
\begin{equation}\label{pbound}
\begin{aligned}
 \int_{t_1}^{t_2} \int_B|DV|^p\phi^2\,dx\,dt
 &\le C |\{\phi\ne0\}|^{2/(n+2)}\\
 &\quad\times\int_{t_1}^{t_2} \int_B(V_t-k)_\pm^2
                \big(Z^2+|\partial_t(Z^2)|+|DZ|^2\big)\,dx\,dt .
\end{aligned}
\end{equation}
By applying H\"older's inequality after passing to the limit, we
avoid having to prove convergence of the measures of the level sets
of $V_t^\varepsilon$.

\step{Step 2. Proof of \eqref{signed}}
Taking $\phi_\varepsilon^2$ as a test function in the equation for
$V^\varepsilon(\cdot,t)$ and integrating in time, we have
\begin{align*}
 \left|\int_{t_1}^{t_2} \int_B V_t^\varepsilon\phi_\varepsilon^2\,dx\,dt\right|
 &=2\left|\int_{t_1}^{t_2} \int_B(\varepsilon^2+|DV^\varepsilon|^2)^{(p-2)/2}
               DV^\varepsilon\cdot D\phi_\varepsilon\,\phi_\varepsilon\,dx\,dt\right|\\
 &\le 2\left(\int_{t_1}^{t_2} \int_B(\varepsilon^2+|DV^\varepsilon|^2)^{(p-2)/2}
                         |D\phi_\varepsilon|^2\,dx\,dt\right)^{1/2}\\
 &\quad\times\left(\int_{t_1}^{t_2} \int_B(\varepsilon^2+|DV^\varepsilon|^2)^{p/2}
                         \phi_\varepsilon^2\,dx\,dt\right)^{1/2}.
\end{align*}
Here we used the Cauchy--Schwarz inequality and the fact that
$|DV^\varepsilon|^2\le\varepsilon^2+|DV^\varepsilon|^2$. We estimated the first factor on
the right-hand side in Step~1. By the dominated convergence theorem, the left-hand side tends to
$\big|\int_{t_1}^{t_2} \int_B V_t\phi^2\,dx\,dt\big|$ and the last
integral tends to $\int_{t_1}^{t_2} \int_B |DV|^p\phi^2\,dx\,dt$. Thus, letting $\varepsilon\to0$ and
applying \eqref{pbound}, we obtain \eqref{signed}.

\step{Step 3. Proof of \eqref{averaged}}
Let $\phi_\varepsilon=Z\min\{(k-V_t^\varepsilon)_+,k-\kappa\}$.
We truncate $(k-V_t^\varepsilon)_+$ at $k-\kappa$ so that the
gradient of the truncation vanishes almost everywhere outside
$\{\kappa<V_t^\varepsilon<k\}$. On this set, the truncation equals
$k-V_t^\varepsilon$ and $1\le |V_t^\varepsilon|^2/\kappa^2$.
Thus, applying the
Cauchy--Schwarz inequality on $\{\kappa<V_t^\varepsilon<k\}$ and estimating
the term involving $DZ$ on the whole cylinder, we obtain
\begin{align*}
 &\int_{t_1}^{t_2} \int_B |D(\phi_\varepsilon^2)|\,dx\,dt\\
 &\quad\le \frac2\kappa
    \left(\int_{t_1}^{t_2} \int_B(\varepsilon^2+|DV^\varepsilon|^2)^{(p-2)/2}
                          |D(k-V_t^\varepsilon)_+|^2 Z^2\,dx\,dt\right)^{1/2}\\
 &\qquad\times\left(\int_{t_1}^{t_2} \int_B\frac{|V_t^\varepsilon|^2(k-V_t^\varepsilon)_+^2 Z^2}
                          {(\varepsilon^2+|DV^\varepsilon|^2)^{(p-2)/2}}\,dx\,dt\right)^{1/2}\\
 &\qquad+2\int_{t_1}^{t_2} \int_B(k-V_t^\varepsilon)_+^2 Z|DZ|\,dx\,dt .
\end{align*}
Combining \eqref{combined} and \eqref{inv} with the inequality
$2Z|DZ|\le Z^2+|DZ|^2$, we have
\begin{equation}\label{var}
 \int_{t_1}^{t_2} \int_B |D(\phi_\varepsilon^2)|\,dx\,dt
 \le C_\kappa\int_{t_1}^{t_2} \int_B (k-V_t^\varepsilon)_+^2
               \big(Z^2+|\partial_t(Z^2)|+|DZ|^2\big)\,dx\,dt .
\end{equation}
We now fix $h>0$ as in the statement of the lemma and integrate the
equation for $V$ over $(t-h,t)$. By Fubini's theorem and the absolute
continuity of $V$ in time, we have for almost every $t\in(t_1,t_2]$
satisfying $t-h>-9/4$
\begin{align*}
 &\operatorname{div}\left(\frac1h\int_{t-h}^t
       |DV(x,\sigma)|^{p-2}DV(x,\sigma)\,d\sigma
                 -|DV(x,t)|^{p-2}DV(x,t)\right)\\
 &\quad=\frac{V(x,t)-V(x,t-h)}{h}-V_t(x,t).
\end{align*}
Here the equality holds in the sense of distributions in $B$.
It follows from \eqref{timegrad} that on the support of $Z$ the
norm of the vector field inside the divergence is bounded by
\begin{equation*}
 \frac{(p-1)L^{p-2}}{h}
       \int_{t-h}^t C|t-\sigma|^{1/p}\,d\sigma\le C h^{1/p}.
\end{equation*}
Since the vector field and its divergence are bounded, a density
argument in $W^{1,1}_0(B)$ allows us to take $\phi_\varepsilon^2$
as a test function for almost every $t$. Integrating in time and
using \eqref{var}, we obtain
\begin{align*}
 &\left|\int_{t_1}^{t_2} \int_B(D_h^-V-V_t)\phi_\varepsilon^2\,dx\,dt\right|
       \le C h^{1/p}\int_{t_1}^{t_2} \int_B|D(\phi_\varepsilon^2)|\,dx\,dt\\
 &\quad\le C_\kappa h^{1/p}\int_{t_1}^{t_2} \int_B(k-V_t^\varepsilon)_+^2
                  \big(Z^2+|\partial_t(Z^2)|+|DZ|^2\big)\,dx\,dt .
\end{align*}
Finally, letting $\varepsilon\to0$ and applying the dominated convergence
theorem, we obtain the same inequality with $\phi$ and $V_t$ in
place of $\phi_\varepsilon$ and $V_t^\varepsilon$, respectively. This together
with \eqref{signed} yields \eqref{averaged}.
\end{proof}
%
%
\section{Improvement of oscillation for the time derivative}\label{sec:one}
We first estimate $V_t$ when the measure of a superlevel or
sublevel set is small. In deriving a positive lower bound for
$V_t$, we have to allow $V_t$ to change sign. This is where we
use \eqref{averaged}.
\subsection{Estimates for sets of small measure}
We recall the following elementary fact. Let $\{Y_j\}_{j\ge0}$
be a sequence of nonnegative numbers
satisfying $Y_{j+1}\le C B^jY_j^{1+\theta}$ for some $C\ge1$, $B>1$
and $\theta>0$. Then it follows by induction that
\begin{equation}\label{geometric}
 Y_0\le C^{-1/\theta}B^{-1/\theta^2}
 \quad\Longrightarrow\quad
 Y_j\le C^{-1/\theta} B^{-1/\theta^2-j/\theta}.
\end{equation}

\begin{lemma}\label{small}
Let $0<R,d\le1$, $0<\kappa\le1$ and $a>0$. There exists a constant
$\nu=\nu(n,p,L,R,d,\kappa)>0$ such that the following statements hold.
\begin{enumerate}[label=\textup{(\roman*)}]
\item Assume that $k\ge\kappa$, $V_t\le k+a$ in $B_R\times(-d,0]$ and
\begin{equation*}
 |\{(x,t)\in B_R\times(-d,0]: V_t(x,t)>k\}|\le\nu .
\end{equation*}
Then $V_t\le k+a/2$ in $B_{R/2}\times(-d/2,0]$.
\item Assume that $V_t\ge\kappa$, $V_t\ge k-a$ in $B_R\times(-d,0]$ and
\begin{equation*}
 |\{(x,t)\in B_R\times(-d,0]: V_t(x,t)<k\}|\le\nu .
\end{equation*}
Then $V_t\ge k-a/2$ in $B_{R/2}\times(-d/2,0]$.
\end{enumerate}
In particular, $\nu$ is independent of $a$.
\end{lemma}
\begin{proof}
For $j\ge0$, let $r_j=(1+2^{-j})/2$ and choose a cut-off function
$Z_j$ which vanishes near the parabolic boundary of
$B_{Rr_j}\times(-dr_j,0]$ and satisfies $Z_j=1$ in
$B_{Rr_{j+1}}\times(-dr_{j+1},0]$ and
$|DZ_j|+|\partial_t Z_j|\le C(R,d)2^j$.

(i) We set $k_j=k+(a/2)(1-2^{-j})$ and denote by $Y_j$ the
measure of $\{V_t>k_j\}$ in $B_{Rr_j}\times(-dr_j,0]$. By
$0\le(V_t-k_j)_+\le a$ and the choice of $Z_j$, we have
\begin{equation*}
 \int_{-dr_j}^0 \int_{B_{Rr_j}}
 (V_t-k_j)_+^2\bigl(Z_j^2+|\partial_t(Z_j^2)|+|DZ_j|^2\bigr)\,dx\,dt
 \le C4^j a^2 Y_j .
\end{equation*}
Observe that $V_t\ge\kappa$ on $\{V_t>k_j\}$ and
$(V_t-k_j)_+\ge k_{j+1}-k_j=a2^{-j-2}$ on $\{V_t>k_{j+1}\}$.
Thus, applying \eqref{signed}, we obtain
\begin{align*}
 \kappa a^2 4^{-j-2}Y_{j+1}
 &\le\int_{-dr_j}^0 \int_{B_{Rr_j}}
 V_t(V_t-k_j)_+^2 Z_j^2\,dx\,dt\\
 &\le C4^j a^2Y_j^{1+1/(n+2)} .
\end{align*}

(ii) We now set $k_j=k-(a/2)(1-2^{-j})$ and denote by $Y_j$ the
measure of $\{V_t<k_j\}$ in the same cylinder. In this case,
$(k_j-V_t)_+\le a$ and $V_t\ge\kappa$ in $B_R\times(-d,0]$.
Moreover, $(k_j-V_t)_+\ge k_j-k_{j+1}=a2^{-j-2}$ on
$\{V_t<k_{j+1}\}$. Hence, it follows from \eqref{signed} that
\begin{equation*}
 \kappa a^2 4^{-j-2}Y_{j+1}
 \le\int_{-dr_j}^0 \int_{B_{Rr_j}}
 V_t(k_j-V_t)_+^2Z_j^2\,dx\,dt
 \le C4^j a^2Y_j^{1+1/(n+2)} .
\end{equation*}

Dividing both sides by $\kappa a^2 4^{-j-2}$, we obtain in either
case $Y_{j+1}\le C_\kappa16^jY_j^{1+1/(n+2)}$, where $C_\kappa$
is independent of $a$. By \eqref{geometric}, we can choose $\nu$
sufficiently small so that $Y_j\to0$ as $j\to\infty$ whenever
$Y_0\le\nu$. Since the measure of the set in $B_{R/2}\times(-d/2,0]$
where the desired inequality fails is bounded by $Y_j$ for every $j$,
this completes the proof.
\end{proof}

In Lemma~\ref{small}(ii), we used the assumption $V_t\ge\kappa$
in the whole cylinder. If $V_t$ changes sign, the integral of
$V_t(k_j-V_t)_+^2Z_j^2$ may be negative even when the measure
of $\{V_t<k_j\}$ is small. We show below that a suitable backward
difference quotient of $V$ is positive on the support of $Z_j$.

\begin{lemma}[Positivity of the time derivative]\label{positive}
There exists a constant $\nu_*>0$ depending only on $n,p,L$ such that
for each $1/4\le K\le1$ we have
\begin{equation}\label{positiveeq}
 |\{V_t<K\}\cap Q_1|\le\nu_*
 \quad\Longrightarrow\quad V_t\ge K/2\quad\text{in }B_{1/2}\times(-1/2,0].
\end{equation}
\end{lemma}
\begin{proof}
As in the proof of Lemma~\ref{small}, let $r_j=(1+2^{-j})/2$,
$k_j=Kr_j$ and
\begin{equation*}
 Y_j=|\{(x,t)\in B_{r_j}\times(-r_j,0]: V_t(x,t)<k_j\}|.
\end{equation*}
We choose the cut-off functions $Z_j$ as above with $R=d=1$.
Since $r_j-r_{j+1}=2^{-j-2}$, we may further assume that the
distance from the support of $Z_j$ to the parabolic boundary of
$B_{r_j}\times(-r_j,0]$ is at least $2^{-j-4}$. By $|V_t|\le1$
and $k_j\le1$, we have
\begin{equation*}
 \int_{-r_j}^0 \int_{B_{r_j}}
 (k_j-V_t)_+^2\bigl(Z_j^2+|\partial_t(Z_j^2)|+|DZ_j|^2\bigr)\,dx\,dt
 \le C4^jY_j .
\end{equation*}

There is nothing to prove if $Y_j=0$ for some $j$. Otherwise, we set
\begin{equation*}
 h_j=\left(\frac{80(64L)^n Y_j}{|B_1|}\right)^{1/(n+1)} .
\end{equation*}
We claim that if $h_j\le2^{-j-4}$, then $D^-_{h_j}V\ge K/4$ on
the support of $Z_j$. We verify the bound for $h_j$ at the end
of the proof.

Indeed, fix $(x,t)$ in the support of $Z_j$. Then
\begin{equation*}
 B_{K h_j/(16L)}(x)\times(t-h_j,t]\subset B_{r_j}\times(-r_j,0] .
\end{equation*}
Since $k_j\ge K/2$, the measure of the set where $V_t<K/2$ in
the smaller cylinder is bounded by $Y_j$. On the other hand,
by the choice of $h_j$ and the fact that $K\ge1/4$, we have
\begin{equation*}
 \frac{h_j}{40}|B_{K h_j/(16L)}|
 =\frac{|B_1|}{40}\left(\frac K{16L}\right)^n h_j^{n+1}
 \ge \frac{|B_1|}{40(64L)^n}h_j^{n+1}=2Y_j .
\end{equation*}
It follows from Fubini's theorem that the set of
$y\in B_{K h_j/(16L)}(x)$ satisfying
$|\{\tau\in(t-h_j,t]:V_t(y,\tau)<K/2\}|\le h_j/40$
has positive measure. Thus, we may choose such a $y$ for which the
fundamental theorem of calculus holds for $V(y,\cdot)$ on every
subinterval. Using $V_t\ge-1$ and the Lipschitz continuity of $V$
in the spatial variables, we obtain
\begin{align*}
 D^-_{h_j}V(y,t)
 &=\frac1{h_j}\int_{t-h_j}^t V_t(y,\tau)\,d\tau
 \ge \frac K2-\frac1{40}\left(1+\frac K2\right)\ge\frac{3K}8,\\
 D^-_{h_j}V(x,t)&\ge\frac{3K}8-\frac{2L}{h_j}|x-y|
 \ge\frac{3K}8-\frac K8=\frac K4 .
\end{align*}
This proves the claim.

Using the claim and applying \eqref{averaged} with
$\kappa=1/16$ and $h=h_j$, we obtain
\begin{align*}
 \frac K4\int_{-r_j}^0 \int_{B_{r_j}}
 \min\{(k_j-V_t)_+,k_j-1/16\}^2 Z_j^2\,dx\,dt
 \le C4^jY_j\bigl(Y_j^{1/(n+2)}+h_j^{1/p}\bigr).
\end{align*}
Note that $Z_j=1$ in $B_{r_{j+1}}\times(-r_{j+1},0]$.
Moreover, on $\{V_t<k_{j+1}\}$, both $(k_j-V_t)_+$ and
$k_j-1/16$ are bounded below by $k_j-k_{j+1}=K2^{-j-2}$,
since $k_{j+1}\ge1/8$. Recalling that $K\ge1/4$ and substituting
the value of $h_j$, we obtain for $Y_j\le1$
\begin{equation*}
 Y_{j+1}\le C16^jY_j\bigl(Y_j^{1/(n+2)}+Y_j^{1/[p(n+1)]}\bigr)
 \le C'16^jY_j^{1+1/[p(n+1)]}.
\end{equation*}

Finally, we show that $h_j\le2^{-j-4}$ for all $j\ge0$.
To this end, fix $D_0\ge\max\{2^{n+1},16^{p(n+1)}\}$ and
choose $\nu_*\le1$ sufficiently small so that
\begin{equation*}
 \left(\frac{80(64L)^n\nu_*}{|B_1|}\right)^{1/(n+1)}
 \le\frac1{16},\quad C'\nu_*^{1/[p(n+1)]}D_0\le1 .
\end{equation*}
By assumption, $Y_0\le\nu_*$. If $Y_j\le\nu_*D_0^{-j}$, then
the first inequality gives $h_j\le2^{-j-4}$. Hence, we can apply
the recursive estimate above and use the second inequality to
deduce that $Y_{j+1}\le\nu_*D_0^{-j-1}$. This proves by induction
that $Y_j\le\nu_*D_0^{-j}$ for all $j\ge0$. Letting $j\to\infty$
and observing that $k_j\to K/2$, we obtain \eqref{positiveeq}.
\end{proof}
\subsection{Improvement of the upper bound}
In order to apply Lemma~\ref{small}(i), we need to estimate the
measure of the set where $V_t$ is close to its upper bound $m$.
For this purpose, we first derive a logarithmic estimate for $V_t$
and then apply the Poincar\'e inequality to the regularized solutions
on each time slice.

\begin{lemma}\label{reduce}
Assume that $V_t\le m$ in $Q_1$. Suppose that for some $a>0$
and $0<\kappa\le1$ we have $m-a\ge\kappa$ and
\begin{equation*}
 |\{V_t\le m-a\}\cap Q_1|\ge\nu |Q_1|,\quad 0<\nu\le1 .
\end{equation*}
Then $V_t\le m-\epsilon a$ in $B_{R_*}\times(-d_*,0]$ for some
constants $R_*,d_*,\epsilon>0$ depending only on $n,p,L,\nu,\kappa$.
\end{lemma}
\begin{proof}
\step{Step 1. A logarithmic estimate}
We first observe that the set of $t_*\in(-1,-\nu/4)$ satisfying
$|\{x\in B_1: V_t(x,t_*)\le m-a\}|\ge(\nu/2)|B_1|$
has positive measure. Otherwise, the measure of
$\{V_t\le m-a\}\cap Q_1$ would be at most
$(\nu/2+\nu/4)|Q_1|$, which contradicts our assumption.

For an integer $J\ge2$ to be determined later, we define
\begin{equation*}
 \Psi(s)=\log^+\frac{a}{m-s+2^{-J}a}\quad(s\le m).
\end{equation*}
Let $\zeta$ be a cut-off function in $B_1$ with $0\le\zeta\le1$.
We claim that for almost every pair $-1<t_*<t<0$,
\begin{equation}\label{log}
 \begin{aligned}
 \int_{B_1}\Psi(V_t(x,t))^2\zeta^2\,dx
 &\le \int_{B_1}\Psi(V_t(x,t_*))^2\zeta^2\,dx\\
 &\quad+2(p-1)L^{p-2}\int_{t_*}^t \int_{B_1}
 \Psi(V_t(x,\tau))|D\zeta|^2\,dx\,d\tau .
 \end{aligned}
\end{equation}
To prove \eqref{log}, we consider the equation satisfied by $D_h^-V$.
Subtracting the equations for $V(\cdot,t)$ and $V(\cdot,t-h)$
and dividing by $h$, we obtain
\begin{equation*}
 \partial_t(D_h^-V)=\operatorname{div}\big(\mathbf{B}_h D(D_h^-V)\big),
\end{equation*}
where
\begin{equation*}
 \mathbf{B}_h\coloneqq \int_0^1
 \left.D_\xi\bigl(|\xi|^{p-2}\xi\bigr)
 \right|_{\xi=(1-b)DV(x,t-h)+bDV(x,t)}\,db .
\end{equation*}
Note that $D_\xi(|\xi|^{p-2}\xi)$ is equal to
$|\xi|^{p-2}\mathrm{Id}_n+(p-2)|\xi|^{p-4}\xi\otimes\xi$ for
$\xi\ne0$ and vanishes at $\xi=0$. Hence, we have
$0\le \mathbf{B}_h\le(p-1)L^{p-2}\mathrm{Id}_n$.
Moreover, for each fixed $0<h<t_*+1$, $D_h^-V$ is Lipschitz
continuous and $D_h^-V\le m$ in $B_1\times(t_*,0]$.

We use $(\Psi^2)'(D_h^-V)\zeta^2$ as a test function. Since
$(\Psi^2)''=2(1+\Psi)(\Psi')^2$ on $\{\Psi>0\}$, by completing
the square, we obtain
\begin{align*}
 &-(\Psi^2)''(D_h^-V)\zeta^2
   \mathbf{B}_hD(D_h^-V)\cdot D(D_h^-V)\\
 &\quad -2(\Psi^2)'(D_h^-V)\zeta \mathbf{B}_hD(D_h^-V)\cdot D\zeta\\
 &\quad\le\frac{2\Psi(D_h^-V)^2}{1+\Psi(D_h^-V)}\mathbf{B}_hD\zeta\cdot D\zeta
 \le 2(p-1)L^{p-2}\Psi(D_h^-V)|D\zeta|^2 .
\end{align*}
Here the left-hand side vanishes almost everywhere on
$\{\Psi(D_h^-V)=0\}$ and the chain rule is justified by the
Lipschitz continuity of $(\Psi^2)'$ on $(-\infty,m]$. Integrating
the above inequality in space and time gives \eqref{log} with
$D_h^-V$ in place of $V_t$.

Since $V_t$ is bounded in $Q_2$, the continuity of translations
in $L^2$ implies that $D_h^-V\to V_t$ in $L^2(Q_1)$ as $h\to0$.
In particular, by passing to a subsequence, we may assume that
$D_h^-V(\cdot,t)\to V_t(\cdot,t)$ in $L^2(B_1)$ for almost every
$t\in(-1,0)$. For each such $t_*$, we have $h<t_*+1$ for all
sufficiently small $h$. Thus, the Lipschitz continuity of $\Psi$
and $\Psi^2$ on $(-\infty,m]$ for fixed $J$ and $a$ allows us to
pass to the limit in both the integrals over $B_1$ and the integral
over $B_1\times(t_*,t]$. This proves \eqref{log}.

We now take $R=1-\nu/(16n)$ and choose $\zeta$ such that
$\zeta=1$ in $B_R$ and $|D\zeta|\le2/(1-R)$. For this choice of
$\zeta$, we may take $t_*$ as in the beginning of Step~1 so that
\eqref{log} holds for all integers $J\ge2$ and almost every
$t\in(t_*,0)$. Indeed, the intersection of countably many sets of
full measure still has full measure.

By the choice of $R$, $|B_1\setminus B_R|\le\nu|B_1|/16$.
Furthermore, $\Psi(V_t)\le J\log2$ in $Q_1$, $\Psi(V_t)=0$ on
$\{V_t\le m-a\}$ and $\Psi(V_t)\ge(J-1)\log 2$ on
$\{V_t>m-a2^{-J}\}$. Therefore, it follows from \eqref{log} that for
almost every $t\in(t_*,0)$, the ratio
$|\{x\in B_1:V_t(x,t)>m-a2^{-J}\}|/|B_1|$ is bounded above by
\begin{equation*}
 \frac{\nu}{16}+
 \left(\frac J{J-1}\right)^2(1-\nu/2)+\frac{C J}{(1-R)^2(J-1)^2}.
\end{equation*}
Since this bound tends to $1-7\nu/16$ as $J\to\infty$, we fix
$J$ so large that the bound is at most $1-\nu/4$. Recalling that
$|B_1\setminus B_R|\le\nu|B_1|/16$, we obtain
$|\{x\in B_R:V_t(x,t)\le m-a2^{-J}\}|\ge 3\nu|B_1|/16$.
In particular, if we set $d=\nu/8$ and $\ell_j=m-a2^{-J-j}$, then
$|\{x\in B_R:V_t(x,t)\le\ell_0\}|\ge(\nu/8)|B_R|$ for almost
every $t\in(-d,0)$.

\step{Step 2. Estimates for the level sets}
In this step, the constant $C$ may also depend on $\nu$.
For each $j\ge0$, let
\begin{equation*}
 E_j=\{(x,t)\in B_R\times(-d,0]: V_t(x,t)>\ell_j\},
 \quad b_j=\ell_{j+1}-\ell_j=a2^{-J-j-1}.
\end{equation*}
By Step~1, on almost every time slice the function
$\min\{(V_t-\ell_j)_+,b_j\}$ vanishes on a subset of $B_R$ of
measure at least $(\nu/8)|B_R|$. On the other hand, this function
is equal to $b_j$ on $E_{j+1}$. Using these two observations, we
first show that
\begin{equation}\label{band}
 b_j|E_{j+1}|\le C\liminf_{\varepsilon\to0}
 \int_{-d}^0 \int_{B_R\cap\{\ell_j<V_t^\varepsilon<\ell_{j+1}\}}
 |DV_t^\varepsilon|\,dx\,dt .
\end{equation}
Indeed, integrating the difference of the values of the above
function over pairs of points in these two sets, we have
\begin{align*}
 \frac{\nu}8|B_R|b_j|E_{j+1}|
 &\le \int_{-d}^0 \int_{B_R} \int_{B_R}
 \Big|\min\{(V_t(x,t)-\ell_j)_+,b_j\}\\
 &\hspace{32mm} -\min\{(V_t(y,t)-\ell_j)_+,b_j\}\Big|\,dx\,dy\,dt .
\end{align*}
Replacing $V_t$ by $V_t^\varepsilon$ on the right-hand side, we introduce
an error of at most $2|B_R|\|V_t^\varepsilon-V_t\|_{L^1(B_R\times(-d,0])}$,
which converges to zero as $\varepsilon\to0$ by \eqref{strong}. Subtracting
the average of $\min\{(V_t^\varepsilon-\ell_j)_+,b_j\}$ over $B_R$ at
each time and applying the $L^1$ Poincar\'e inequality, we can
estimate the resulting integral from above by
\begin{equation*}
 C_nR|B_R|\int_{-d}^0 \int_{B_R\cap\{\ell_j<V_t^\varepsilon<\ell_{j+1}\}}
 |DV_t^\varepsilon|\,dx\,dt ,
\end{equation*}
since the gradient of the truncation vanishes almost everywhere
outside $\{\ell_j<V_t^\varepsilon<\ell_{j+1}\}$. Letting $\varepsilon\to0$,
we obtain \eqref{band}.

We next choose a cut-off function supported in $Q_1$ and equal
to one in $B_R\times(-d,0]$, independently of $j$. Applying
\eqref{combined} to $(V_t^\varepsilon-\ell_j)_+$ and using \eqref{strong}
on the right-hand side of \eqref{combined}, we obtain
\begin{equation*}
 \limsup_{\varepsilon\to0}
 \int_{-d}^0 \int_{B_R\cap\{V_t^\varepsilon>\ell_j\}}
 (\varepsilon^2+|DV^\varepsilon|^2)^{(p-2)/2}|DV_t^\varepsilon|^2\,dx\,dt
 \le C b_j^2 .
\end{equation*}
Here we used $(V_t-\ell_j)_+\le m-\ell_j=2b_j$ in $Q_1$ after
passing to the limit on the right-hand side. We do not need the
bound $V_t^\varepsilon\le m$.

By the Cauchy--Schwarz inequality, we have
\begin{align*}
 &\left(\int_{-d}^0 \int_{B_R\cap\{\ell_j<V_t^\varepsilon<\ell_{j+1}\}}
 |DV_t^\varepsilon|\,dx\,dt\right)^2\\
 &\quad\le
 \left(\int_{-d}^0 \int_{B_R\cap\{V_t^\varepsilon>\ell_j\}}
 (\varepsilon^2+|DV^\varepsilon|^2)^{(p-2)/2}|DV_t^\varepsilon|^2\,dx\,dt\right)\\
 &\qquad\times
 \left(\int_{-d}^0 \int_{B_R\cap\{\ell_j<V_t^\varepsilon<\ell_{j+1}\}}
 \frac{1}{(\varepsilon^2+|DV^\varepsilon|^2)^{(p-2)/2}}\,dx\,dt\right).
\end{align*}
Since $V_t^\varepsilon>\ell_j\ge\kappa$ on $\{\ell_j<V_t^\varepsilon<\ell_{j+1}\}$,
the second integral on the right-hand side is bounded above by
\begin{equation*}
 \frac1{\kappa^2}\int_{-d}^0 \int_{B_R}
 \frac{|V_t^\varepsilon|^2}{(\varepsilon^2+|DV^\varepsilon|^2)^{(p-2)/2}}\,dx\,dt
 \le C_\kappa
\end{equation*}
by \eqref{inv}. For each fixed $j$, we take a sequence $\varepsilon\to0$
along which the second integral converges to its lower limit. Along
the same sequence, the upper limit of the first integral is bounded
by $Cb_j^2$. Combining these estimates with \eqref{band}, we obtain
\begin{equation*}
 b_j^2|E_{j+1}|^2\le C b_j^2\liminf_{\varepsilon\to0}
 \int_{-d}^0 \int_{B_R\cap\{\ell_j<V_t^\varepsilon<\ell_{j+1}\}}
 \frac{1}{(\varepsilon^2+|DV^\varepsilon|^2)^{(p-2)/2}}\,dx\,dt .
\end{equation*}
Dividing both sides by $b_j^2$ and summing over $j=0,\ldots,N-1$,
we obtain, in view of $E_N\subset E_{j+1}$,
\begin{align*}
 N|E_N|^2
 &\le C\sum_{j=0}^{N-1}\liminf_{\varepsilon\to0}
 \int_{-d}^0 \int_{B_R\cap\{\ell_j<V_t^\varepsilon<\ell_{j+1}\}}
 \frac{1}{(\varepsilon^2+|DV^\varepsilon|^2)^{(p-2)/2}}\,dx\,dt\\
 &\le \frac C{\kappa^2}\liminf_{\varepsilon\to0}
 \int_{-d}^0 \int_{B_R}
 \frac{|V_t^\varepsilon|^2}{(\varepsilon^2+|DV^\varepsilon|^2)^{(p-2)/2}}\,dx\,dt
 \le C_\kappa .
\end{align*}
Here we used the fact that a finite sum of lower limits is bounded
above by the lower limit of the sum. Moreover, for each fixed $\varepsilon$,
the sets $\{\ell_j<V_t^\varepsilon<\ell_{j+1}\}$ are pairwise disjoint,
and hence the last estimate follows from \eqref{inv}.

\step{Step 3. Conclusion}
By Step~2, we can choose $N$ sufficiently large so that $|E_N|$ is
less than the constant given in Lemma~\ref{small}(i) for
$B_R\times(-d,0]$. Applying the lemma with $k=\ell_N$ and
$m-\ell_N$ in place of $a$, we have $V_t\le m-2^{-J-N-1}a$
in $B_{R/2}\times(-d/2,0]$. Since both $J$ and $N$ are independent
of $a$, this completes the proof.
\end{proof}
\subsection{An alternative for the time derivative}
The preceding lemmas give the following alternative. In a smaller
cylinder, either we can reduce the bound for $|v_s|$ or $v_s$ has
a fixed sign and is bounded away from zero. In the latter case,
we can reduce the oscillation of $v_s$ by a fixed factor at the
next step.
\begin{proposition}\label{alternative}
Let $v$ be a weak solution to \eqref{eq:p} in $Q_1$ with
$|Dv|\le\Lambda$ and $|v_s|\le1$, where $\Lambda\ge1$. Then there
exist constants $c\in(0,1/4)$ and $\tau,\rho\in[1/2,1)$ depending
only on $n,p,\Lambda$ such that the following statements hold.
\begin{enumerate}[label=\textup{(\alph*)}]
\item At least one of the following inequalities holds almost
everywhere in $\mathcal{Q}_c^1$.
\begin{equation*}
 |v_s|\le\tau,\quad v_s\ge1/8,\quad v_s\le-1/8 .
\end{equation*}
\item If $v_s\ge1/8$ almost everywhere in $Q_1$ or $v_s\le-1/8$
almost everywhere in $Q_1$, then
$\osc_{\mathcal{Q}_c^1} v_s\le\rho\,\osc_{Q_1}v_s$.
\end{enumerate}
\end{proposition}
\begin{proof}
In order to apply the preceding lemmas, we consider
$V(x,t)=4^{p'}[v(x/4,t/4^{p'})-v(0,0)]$ in $Q_2$. Since
$4^{p'}>4$, $V$ is well defined and satisfies
$|DV|\le4^{p'-1}\Lambda$ and $V_t=v_s$ at the corresponding
points. Moreover, $|DV|^{p-2}DV=4|Dv|^{p-2}Dv$. Taking the
divergence with respect to $x$ gives an additional factor $1/4$,
and hence $V$ is a solution to \eqref{eq:p} in $Q_2$.

(a) Let $m=\esup_{Q_1}V_t$. If $m<1/2$, then $V_t\le1/2$
in $Q_1$. Suppose now that $m\ge1/2$. If
$|\{V_t<m/2\}\cap Q_1|\le\nu_*$, then applying Lemma~\ref{positive}
with $K=m/2$, we obtain $V_t\ge m/4\ge1/8$ in
$B_{1/2}\times(-1/2,0]$. Otherwise, we apply Lemma~\ref{reduce}
with $a=m/2$, $\kappa=1/4$ and $\nu=\min\{1/2,\nu_*/|Q_1|\}$ to
obtain $V_t\le(1-\epsilon/2)m\le1-\epsilon/2$ in
$B_{R_*}\times(-d_*,0]$.

Repeating the same argument for $-V$, we conclude that either
$V_t\ge1/8$, $V_t\le-1/8$ or $|V_t|\le\tau$ in a smaller cylinder,
where $\tau=\max\{1/2,1-\epsilon/2\}$.

(b) Replacing $V$ by $-V$ if necessary, we may assume that
$V_t\ge1/8$ in $Q_1$. Let $m=\esup_{Q_1}V_t$,
$l=\einf_{Q_1}V_t$ and $\omega=m-l$. There is nothing to prove if
$\omega=0$. For $\omega>0$, let $\nu_0$ be the constant given
in Lemma~\ref{small}(ii) for $Q_1$ with $\kappa=1/8$.
If $|\{V_t<l+\omega/2\}\cap Q_1|\le\nu_0$, then
Lemma~\ref{small}(ii) with $k=l+\omega/2$, $a=\omega/2$ and
$\kappa=1/8$ yields $V_t\ge l+\omega/4$ in
$B_{1/2}\times(-1/2,0]$. On the other hand, if
$|\{V_t<l+\omega/2\}\cap Q_1|>\nu_0$, then we apply
Lemma~\ref{reduce} with the same $a,\kappa$ and
$\nu=\min\{1/2,\nu_0/|Q_1|\}$ to obtain
$V_t\le m-\epsilon\omega/2$ in $B_{R_*}\times(-d_*,0]$.
Thus, in either case, the oscillation of $V_t$ in the smaller
cylinder is bounded by $\rho\omega$, where
$\rho=\max\{3/4,1-\epsilon/2\}$. Note that
$\omega\le\osc_{Q_1}v_s$.

Scaling back, we obtain (a) and (b) in $\mathcal{Q}_c^1$ for
some $c\in(0,1/4)$ depending only on $n,p,\Lambda$. Indeed, it
suffices to choose $4c\le1/2$, $4c\le R_*$ and $(4c)^{p'}\le d_*$
for each of the cylinders $B_{R_*}\times(-d_*,0]$ obtained above. By construction, $\tau,\rho\in[1/2,1)$.
\end{proof}
%
%
\section{Proofs of the main results}\label{sec:iteration}
To apply Proposition~\ref{alternative} at each step, we need a
uniform bound for the gradient of the rescaled solution. We
distinguish two cases according to the size of the gradient at
the origin.
\subsection{Gradient estimate in the degenerate case}
Let $v$ be as in Proposition~\ref{alternative}. For
$0<\lambda<1/8$ and $1/2\le b\le1$, we estimate $Dv$ in
$\mathcal{Q}_\lambda^b$. Suppose first that
\begin{equation*}
 |Dv(0,0)|\le(\lambda/2)^{p'-1}.
\end{equation*}
Applying Lemma~\ref{camp} to $v(\cdot,0)$ with $A=1$, we obtain
\begin{equation*}
 \sup_{B_{2\lambda}}|Dv(\cdot,0)|
 \le C\left((\lambda/2)^{p'-1}+(2\lambda)^\mu\Lambda
                    +(2\lambda)^{p'-1}\right).
\end{equation*}
Since $|v_s|\le1$ in $Q_1$, for any
$-\lambda^{p'}b^{p'-2}<s\le0$, we have
\begin{equation*}
 \osc_{B_{2\lambda}}v(\cdot,s)
 \le4\lambda\sup_{B_{2\lambda}}|Dv(\cdot,0)|
          +2\lambda^{p'}b^{p'-2}.
\end{equation*}
Thus, applying \eqref{lip} to $v(\cdot,s)$ in $B_{2\lambda}$
with $A=1$ yields
\begin{equation*}
 \sup_{B_\lambda}|Dv(\cdot,s)|
 \le C\left(\lambda^{p'-1}+\Lambda\lambda^\mu
                +\lambda^{p'-1}b^{p'-2}\right).
\end{equation*}
Dividing the last term by $(b\lambda)^{p'-1}$ gives
$b^{-1}\le2$. Consequently,
there exists a constant $C_1=C_1(n,p)\ge1$, independent of
$b,\lambda$ and $\Lambda$, such that
\begin{equation}\label{propag}
 \frac{\sup_{\mathcal{Q}_\lambda^b}|Dv|}{(b\lambda)^{p'-1}}
 \le C_1\left(1+\Lambda\lambda^{\mu-(p'-1)}\right).
\end{equation}
Now, set $\Lambda=2C_1$. For this choice of $\Lambda$, let
$c,\rho$ and $\tau$ be the constants given in
Proposition~\ref{alternative}. Since $\mu>p'-1$, we may choose
$\lambda\in(0,1/8)$ sufficiently small so that
\begin{equation}\label{choices}
 C_1\lambda^{\mu-(p'-1)}\le\tfrac12,\quad
 \lambda\le c,\quad 2^{2-p'}\lambda^{p'}\le c^{p'}.
\end{equation}
By the last two inequalities, $\mathcal{Q}_\lambda^b\subset\mathcal{Q}_c^1$ for
any $b\in[1/2,1]$. Moreover, by the first inequality, the right-hand
side of \eqref{propag} is bounded by $C_1+\Lambda/2=\Lambda$.
Thus, rescaling from $\mathcal{Q}_\lambda^b$ to $Q_1$ preserves
the bound $\Lambda$ for the gradient. Note that
$C_1,\Lambda,c,\rho,\tau$ and $\lambda$ depend only on $n$ and $p$.
\subsection{The nondegenerate case}
We next consider the case $|Dv(0,0)|>(\lambda/2)^{p'-1}$.
By \eqref{timegrad} and scaling, there exists a constant
$d_0\in(0,1/4)$ depending only on $n,p,\lambda$ and $\Lambda$
such that
\begin{equation*}
 |Dv(y,s)-Dv(0,0)|\le\tfrac12(\lambda/2)^{p'-1}
 \quad\text{on }Q_{2d_0}.
\end{equation*}
Let $(y,s)\in Q_{d_0}$ and $0<h<d_0^2$. Since both $(y,s)$
and $(y,s-h)$ belong to $Q_{2d_0}$, the line segment joining
$Dv(y,s-h)$ and $Dv(y,s)$ is contained in the closed ball
of radius $\tfrac12(\lambda/2)^{p'-1}$ centered at $Dv(0,0)$.
In particular, the distance from the origin to this line segment
is at least $\tfrac12(\lambda/2)^{p'-1}$.

As in the proof of Lemma~\ref{reduce}, $D_h^-v$ is a weak solution
to a linear parabolic equation in divergence form in $Q_{d_0}$.
Indeed, the coefficient matrix is given by the average of
\begin{equation*}
 |\xi|^{p-2}\left(\mathrm{Id}_n+(p-2)\frac{\xi\otimes\xi}{|\xi|^2}\right)
\end{equation*}
over the above line segment. Thus, its eigenvalues are bounded
from below and above by
$\big(\tfrac12(\lambda/2)^{p'-1}\big)^{p-2}$ and
$(p-1)\Lambda^{p-2}$, respectively, independently of $h$.

We observe that $D_h^-v$ lies between the essential infimum and
the essential supremum of $v_s$ in $Q_1$. Subtracting the mean
of these two numbers from $D_h^-v$ and applying the parabolic
De Giorgi--Nash--Moser estimate \cite{DiB,Moser}, we obtain
\begin{equation*}
 \osc_{Q_\delta} D_h^-v\le
 C(\delta/d_0)^{\alpha_N}\osc_{Q_1}v_s
 \quad(0<\delta<d_0/2).
\end{equation*}
Here we may first apply the estimate in cylinders with terminal
time $t<0$ and then let $t\to0$.
Since $D_h^-v\to v_s$ in $L^2(Q_{d_0})$ as $h\to0$, we may
assume, by passing to a subsequence, that the convergence holds
almost everywhere. Thus, the same oscillation estimate holds
for $v_s$. For $d_0/2\le\delta\le1$, we simply use the inclusion
$Q_\delta\subset Q_1$. Combining these two estimates, we have
\begin{equation}\label{N}
 \osc_{Q_\delta}v_s\le C_N\delta^{\alpha_N}\osc_{Q_1}v_s
 \quad(0<\delta\le1),
\end{equation}
where $C_N,\alpha_N>0$ depend only on $n$ and $p$. In particular,
if the iteration terminates after finitely many steps, we can
apply \eqref{N} with the estimate for $\osc_{Q_1}v_s$ obtained
up to that step.
\subsection{Iteration}
Fix $(x_0,t_0)\in Q_{5/8}$ and let $r_0=1/8$. Let $M_1$ be the
constant given in \eqref{basic} and set
\begin{equation*}
 A_0=\max\{1,M_1,r_0^{-1}M_1^{p-1}\}.
\end{equation*}
Note that $A_0$ depends only on $n,p$ and $M_0$. Moreover, we have
$\mathcal{Q}_{r_0}^{A_0}(x_0,t_0)\subset Q_{3/4}$, since $5/8+r_0=3/4$ and
\begin{equation*}
 (5/8)^2+r_0^{p'}A_0^{p'-2}
 \le(5/8)^2+r_0<(3/4)^2.
\end{equation*}
By the choice of $A_0$, it follows from \eqref{basic} and
\eqref{scale} that
$|v_s|\le1$ and $|Dv|\le\Lambda$ in $Q_1$.

Let $r_k=\lambda^kr_0$. Assume that $A_k$ has been chosen so
that the function $v$ obtained by rescaling $u$ in
$\mathcal{Q}_{r_k}^{A_k}(x_0,t_0)$ satisfies the above two inequalities.
If $|Dv(0,0)|>(\lambda/2)^{p'-1}$, we stop the iteration and
apply \eqref{N}. Otherwise, we determine $A_{k+1}$ as follows.
\begin{enumerate}[label=\textup{(\roman*)}]
\item We first apply Proposition~\ref{alternative}(a). If
$v_s\ge1/8$ or $v_s\le-1/8$ almost everywhere in $\mathcal{Q}_c^1$,
we set $A_{k+1}=A_k$ and proceed as in (ii) from the next step.
Otherwise, $|v_s|\le\tau$ almost everywhere in $\mathcal{Q}_c^1$.
In this case, we set $A_{k+1}=\tau A_k$ and repeat (i) at
the next step.
\item Once either of the two sign conditions in (i) holds, we
keep $A_{k+1}=A_k$ at each subsequent step. Since the cylinders
are nested, the same sign condition now holds in $Q_1$ after
rescaling. Thus, applying Proposition~\ref{alternative}(b), we
reduce the oscillation of $v_s$ by a factor of $\rho$.
\end{enumerate}
We verify that the bounds for the gradient and the time derivative
are preserved at the next step. In both cases,
$b=A_{k+1}/A_k\in[1/2,1]$. Observe that
$\mathcal{Q}_{r_{k+1}}^{A_{k+1}}(x_0,t_0)$ corresponds to $\mathcal{Q}_\lambda^b$
under the scaling at the $k$th step. Indeed, $r_{k+1}/r_k=\lambda$
and the ratio of the time lengths is given by
\begin{equation*}
 \frac{r_{k+1}^{p'}A_{k+1}^{p'-2}}
      {r_k^{p'} A_k^{p'-2}}
 =\lambda^{p'}b^{p'-2}.
\end{equation*}
Moreover, by \eqref{scale}, the gradient and the time derivative
of the rescaled function at the next step are
$(b\lambda)^{1-p'}Dv$ and $v_s/b$, respectively, at the
corresponding points. Since $\mathcal{Q}_\lambda^b\subset\mathcal{Q}_c^1$ by
\eqref{choices}, combining Proposition~\ref{alternative} with
\eqref{propag} and scaling back to $u$, we obtain
\begin{equation*}
 |u_t|\le A_{k+1},\quad
 |Du|\le\Lambda(A_{k+1}r_{k+1})^{p'-1}
 \quad\text{on }\mathcal{Q}_{r_{k+1}}^{A_{k+1}}(x_0,t_0).
\end{equation*}
In (ii), we have $b=1$, and hence the lower bound $|v_s|\ge1/8$
is also preserved.
\subsection{Oscillation estimate for the time derivative}
Let us choose
\begin{equation}\label{eq:alpha}
 \alpha=\min\left\{\frac{p'-1}{2},
    \frac{p'\alpha_N}{2+\alpha_N(2-p')},
    \frac{\log(\max\{\tau,\rho\})}{\log\lambda}\right\}.
\end{equation}
With this choice of $\alpha$, we have
\begin{equation*}
 1<p'-\alpha(2-p')<2,\quad
 \frac{\alpha_N}{2}\left(p'-\alpha(2-p')\right)\ge\alpha.
\end{equation*}
Suppose that in the first $k$ steps we have reduced the bound
for $|u_t|$ by the factor $\tau$ a total of $i$ times and the
oscillation of $u_t$ by the factor $\rho$ a total of $j$ times.
Observe that
$i+j\ge k-1$, since there is at most one step at which we
obtain a sign condition in (i) and make neither reduction.

After the first $i$ steps, we have $|u_t|\le A_0\tau^i$.
Starting with the resulting bound $2A_0\tau^i$ for the oscillation,
we apply (ii) $j$ times. Thus, for every $k$ for which $A_k$ is
defined, including the last step if the iteration terminates, we have
\begin{equation}\label{dec}
 \osc_{\mathcal{Q}_{r_k}^{A_k}(x_0,t_0)}u_t
 \le 2A_0\tau^i\rho^j
 \le 2A_0(\max\{\tau,\rho\})^{k-1}
 \le C A_0(r_k/r_0)^\alpha .
\end{equation}
The last inequality follows from $\max\{\tau,\rho\}\le\lambda^\alpha$
by \eqref{eq:alpha}. The order of (i) and (ii) is important here,
since a smaller bound for $|u_t|$ alone need not give a smaller
bound for its oscillation.

\begin{proof}[Proof of Theorem~\ref{main}]
We first derive an oscillation estimate in cylinders with $A_0$
fixed. Since $A_k\le A_0$, we have
\begin{equation*}
 \mathcal{Q}_{r_k}^{A_0}(x_0,t_0)\subset\mathcal{Q}_{r_k}^{A_k}(x_0,t_0).
\end{equation*}
Hence, for $\lambda r_k<r\le r_k$, applying \eqref{dec} and
using $r_k^\alpha\le\lambda^{-\alpha}r^\alpha$, we obtain the
desired estimate in $\mathcal{Q}_r^{A_0}(x_0,t_0)$. This proves the estimate
for all $0<r\le r_0$ if the iteration continues indefinitely.

Suppose now that the iteration terminates at the $k$th step. It
remains to consider $0<r\le r_k$. Under the scaling at this step,
$\mathcal{Q}_r^{A_0}(x_0,t_0)$ is transformed into a cylinder with radius
$r/r_k$ and time length
\begin{equation*}
 (r/r_k)^{p'}(A_k/A_0)^{2-p'}\le(r/r_k)^{p'}.
\end{equation*}
Since $p'<2$, this cylinder is contained in $Q_{(r/r_k)^{p'/2}}$.
Applying \eqref{N} and scaling back to $u$, we obtain from
\eqref{dec} and $p'\alpha_N/2\ge\alpha$ that
\begin{equation*}
 \osc_{\mathcal{Q}_r^{A_0}(x_0,t_0)}u_t
 \le C_N (r/r_k)^{p'\alpha_N/2}
       \osc_{\mathcal{Q}_{r_k}^{A_k}(x_0,t_0)}u_t
 \le C(n,p,M_0)r^\alpha .
\end{equation*}
Consequently, in both cases, we have
\begin{equation}\label{ordinary}
 \osc_{\mathcal{Q}_r^{A_0}(x,t)}u_t\le C(n,p,M_0)r^\alpha
 \quad((x,t)\in Q_{5/8},\ 0<r\le r_0).
\end{equation}
We next show that $u$ is differentiable with respect to $t$ at
every point of $Q_{5/8}$. Since the cylinders $\mathcal{Q}_r^{A_0}(x,t)$
are nested, the difference between any two averages of $u_t$
over these cylinders is bounded by the oscillation of $u_t$
in the larger one. Thus, by \eqref{ordinary}, we can define
\begin{equation*}
 u_t^*(x,t)\coloneqq\lim_{r\to 0}
 \frac{1}{|\mathcal{Q}_r^{A_0}(x,t)|}
 \iint_{\mathcal{Q}_r^{A_0}(x,t)}u_t(y,s)\,dy\,ds .
\end{equation*}
To see that $u_t^*=u_t$ almost everywhere, let us extend $u_t$
by zero outside $Q_{3/4}$. Then the $L^1(Q_{5/8})$ norm of the
difference between the above average and $u_t$ is bounded by
\begin{equation*}
 \sup_{(y,s)\in\mathcal{Q}_r^{A_0}}
 \iint_{\mathbb{R}^n\times\mathbb{R}}|u_t(x+y,t+s)-u_t(x,t)|\,dx\,dt ,
\end{equation*}
which tends to zero as $r\to0$ by the continuity of translations
in $L^1$. Hence, $u_t^*=u_t$ almost everywhere in $Q_{5/8}$.

For any two distinct points $(x,t),(y,s)\in Q_{5/8}$, we may
assume without loss of generality that $s\le t$. Set
\begin{equation*}
 a=\max\left\{|x-y|,\big((t-s)A_0^{2-p'}\big)^{1/p'}\right\}.
\end{equation*}
If $2a\le r_0$, then for any sufficiently small $r>0$, both
$\mathcal{Q}_r^{A_0}(x,t)$ and $\mathcal{Q}_r^{A_0}(y,s)$ are contained in
$\mathcal{Q}_{2a}^{A_0}(x,t)$. By \eqref{ordinary}, the difference of
the two averages is bounded by $C(2a)^\alpha$. Letting $r\to0$,
we obtain \eqref{holder} for $u_t^*$ in this case. If $2a>r_0$,
the same conclusion follows from the boundedness of $u_t^*$.

Finally, by the fundamental theorem of calculus, for almost every
$x\in B_{5/8}$, we have
\begin{equation}\label{eq:vertical}
 u(x,t)-u(x,s)=\int_s^t u_t^*(x,\xi)\,d\xi
\end{equation}
for all $s,t\in(-(5/8)^2,0]$. Since both sides are continuous
in $x$, the equality holds for every $x\in B_{5/8}$. Thus $u_t$ exists at every point of $Q_{5/8}$ and coincides
with $u_t^*$. By translation and scaling, the same conclusion
holds locally in $Q_1$.
\end{proof}
\subsection{Estimates in intrinsic cylinders}
\begin{proof}[Proof of Theorem~\ref{intrinsic}]
For the proof of Corollary~\ref{zeros}, we establish the estimates
for $(x_0,t_0)\in Q_{5/8}$. We first claim that
\begin{equation}\label{eq:match}
 A_k\le C_*\bigl(|u_t(x_0,t_0)|+r_k^\alpha\bigr),\quad
 C_*=\max\{8,A_0r_0^{-\alpha}\}.
\end{equation}
Indeed, as long as we reduce the bound for $|u_t|$ at each step,
$A_k=A_0\tau^k\le A_0(r_k/r_0)^\alpha$. On the other hand, if one
of the sign conditions in (i) holds, then $|u_t|\ge A_k/8$ in
the first such cylinder and in all subsequent cylinders. In
particular, $|u_t(x_0,t_0)|\ge A_k/8$ by the continuity of $u_t$.
This proves \eqref{eq:match}.

Let $c=C_*^{p'-2}$ in \eqref{eq:hatQ}. Here $c$ depends
only on $n,p$ and $M_0$ and need not coincide with the constant
$c$ in Proposition~\ref{alternative}. By \eqref{eq:match}, we have
\begin{equation*}
 \mathcal{Q}_{r_k}[u_t](x_0,t_0)\subset\mathcal{Q}_{r_k}^{A_k}(x_0,t_0).
\end{equation*}
Moreover, for any $0<r\le R\le r_0$, we observe that
\begin{equation}\label{eq:ratio}
 \begin{aligned}
 \frac{|u_t(x_0,t_0)|+R^\alpha}{|u_t(x_0,t_0)|+r^\alpha}
 &\le (R/r)^\alpha,\\
 \frac{r^{p'}}{R^{p'}}
 \left(\frac{|u_t(x_0,t_0)|+R^\alpha}{|u_t(x_0,t_0)|+r^\alpha}\right)^{2-p'}
 &\le (r/R)^{p'-\alpha(2-p')} .
 \end{aligned}
\end{equation}
Since the left-hand side of the second inequality is the ratio
of the time lengths of $\mathcal{Q}_r[u_t](x_0,t_0)$ and
$\mathcal{Q}_R[u_t](x_0,t_0)$, the cylinders are nested. Hence, if
$\lambda r_k<r\le r_k$, the desired estimate follows from
\eqref{dec}.

As in the proof of Theorem~\ref{main}, it remains to consider
$0<r\le r_k$ when the iteration terminates at the $k$th step.
By \eqref{eq:ratio}, after rescaling $\mathcal{Q}_{r_k}^{A_k}(x_0,t_0)$
to $Q_1$, the cylinder $\mathcal{Q}_r[u_t](x_0,t_0)$ has radius $r/r_k$
and time length at most $(r/r_k)^{p'-\alpha(2-p')}$.
Since $p'-\alpha(2-p')<2$, the rescaled cylinder is contained
in the standard parabolic cylinder of radius
\begin{equation*}
 (r/r_k)^{\frac12\left(p'-\alpha(2-p')\right)} .
\end{equation*}
Combining \eqref{N} and \eqref{dec} and scaling back, we obtain
\begin{equation*}
 \osc_{\mathcal{Q}_r[u_t](x_0,t_0)}u_t
 \le C_N(r/r_k)^{\frac{\alpha_N}{2}
          \left(p'-\alpha(2-p')\right)}
             \osc_{\mathcal{Q}_{r_k}^{A_k}(x_0,t_0)}u_t
 \le Cr^\alpha ,
\end{equation*}
where the last inequality follows from the choice of $\alpha$
in \eqref{eq:alpha}. This completes the proof of
\eqref{eq:intrinsic}.

We now assume that $Du(x_0,t_0)=0$. In this case, the gradient
of the rescaled solution vanishes at the origin at every step.
Thus, the iteration continues indefinitely. Given $0<r\le r_0$,
choose $k$ such that $\lambda r_k<r\le r_k$. By the gradient
estimate at the $k$th step, \eqref{eq:match} and \eqref{eq:ratio},
we have
\begin{equation*}
 \sup_{\mathcal{Q}_r[u_t](x_0,t_0)}|Du|
 \le\Lambda(A_kr_k)^{p'-1}
 \le C\left[r\bigl(|u_t(x_0,t_0)|+r^\alpha\bigr)\right]^{p'-1}.
\end{equation*}
Moreover, it follows from \eqref{eq:intrinsic} that
$\sup_{\mathcal{Q}_r[u_t](x_0,t_0)}|u_t|
\le C(|u_t(x_0,t_0)|+r^\alpha)$. For any
$(y,s)\in\mathcal{Q}_r[u_t](x_0,t_0)$, we estimate
$|u(x_0,s)-u(x_0,t_0)|$ by integrating in time and
$|u(y,s)-u(x_0,s)|$ by integrating along the line segment
joining $x_0$ and $y$. Combining these two estimates yields
\begin{align*}
 &\sup_{\mathcal{Q}_r[u_t](x_0,t_0)}|u-u(x_0,t_0)|\\
 &\quad\le C r^{p'}\bigl(|u_t(x_0,t_0)|+r^\alpha\bigr)^{1-(2-p')}
        +Cr\left[r\bigl(|u_t(x_0,t_0)|+r^\alpha\bigr)\right]^{p'-1}\\
 &\quad\le Cr\left[r\bigl(|u_t(x_0,t_0)|+r^\alpha\bigr)\right]^{p'-1}.
 \qedhere
\end{align*}
\end{proof}

We prove Corollary~\ref{twosided} first, since we will use
\eqref{eq:both} for both $s<t$ and $s>t$ in the proof of
Corollary~\ref{zeros}.
\begin{proof}[Proof of Corollary~\ref{twosided}]
Let $(x,t),(y,s)\in Q_{5/8}$ be two distinct points. Without
loss of generality, we may assume that $s\le t$. Set
\begin{equation*}
 r=K\left(|x-y|+
    \bigl((t-s)|u_t(x,t)|^{2-p'}\bigr)^{1/p'}
    +(t-s)^{\frac{1}{p'-\alpha(2-p')}}\right),
\end{equation*}
where $K>1$ is chosen sufficiently large so that
$K^{-p'}+K^{-(p'-\alpha(2-p'))}<c$.
Since $0<2-p'<1$, the choice of $r$ gives
\begin{align*}
 (t-s)\bigl(|u_t(x,t)|+r^\alpha\bigr)^{2-p'}
 &\le (t-s)|u_t(x,t)|^{2-p'}
           +(t-s)r^{\alpha(2-p')}\\
 &\le \left(K^{-p'}+K^{-(p'-\alpha(2-p'))}\right)r^{p'}
 <cr^{p'} .
\end{align*}
Thus, if $r\le r_0$, then $(y,s)\in\mathcal{Q}_r[u_t](x,t)$ and we
can apply \eqref{eq:intrinsic}. If $r>r_0$, we use the boundedness
of $u_t$. In either case, we obtain
\begin{equation*}
 |u_t(x,t)-u_t(y,s)|
 \le C\left(|x-y|^\alpha+
      \bigl((t-s)|u_t(x,t)|^{2-p'}\bigr)^{\alpha/p'}
      +(t-s)^{\frac{\alpha}{p'-\alpha(2-p')}}\right).
\end{equation*}
In order to obtain a symmetric estimate, we observe that
\begin{equation*}
 |u_t(x,t)|\le\min\{|u_t(x,t)|,|u_t(y,s)|\}+|u_t(x,t)-u_t(y,s)|.
\end{equation*}
Since $0<\alpha(2-p')/p'<1$, the corresponding power of the sum
is bounded by the sum of the powers. Applying Young's inequality
to the term involving the difference, we have
\begin{align*}
 &C(t-s)^{\alpha/p'}|u_t(x,t)-u_t(y,s)|^{\frac{\alpha(2-p')}{p'}}\\
 &\quad\le\tfrac12|u_t(x,t)-u_t(y,s)|
        +C'(t-s)^{\frac{\alpha}{p'}\cdot\frac{p'}{p'-\alpha(2-p')}}\\
 &\quad=\tfrac12|u_t(x,t)-u_t(y,s)|
        +C'(t-s)^{\frac{\alpha}{p'-\alpha(2-p')}} .
\end{align*}
Absorbing the first term into the left-hand side, we obtain
\eqref{eq:both}. Finally, if $y=x$ and $u_t(x,t)=0$, applying
this estimate to $(x,t)$ and $(x,\xi)$ for each $\xi$ between
$s$ and $t$ and integrating in \eqref{eq:vertical}, we obtain
the last assertion.
\end{proof}

\begin{proof}[Proof of Corollary~\ref{zeros}]
Let $(x,t)\in Q_{1/2}$ be such that $Du(x,t)=0$ and $u_t(x,t)=0$.
Fix $0<r\le1/16$, $|s-t|\le r^{p'-\alpha(2-p')}$,
$s\le0$ and $y\in B_{2r}(x)$. Note that $(y,s)\in Q_{5/8}$,
since $1/2+2r\le5/8$ and
\begin{equation*}
 1/4+r^{p'-\alpha(2-p')}
 \le1/4+r\le5/16<(5/8)^2.
\end{equation*}
Since $u_t(x,t)=0$, applying \eqref{eq:both} yields
$|u_t(y,s)|\le Cr^\alpha$ for both $s\le t$ and $s>t$.
On the other hand, since $Du(x,t)=0$, we may apply
\eqref{eq:stationary} with radius $2r$ to estimate
$|u(y,t)-u(x,t)|$. Integrating in time at $y$ and using
$p'-\alpha(2-p')+\alpha=1+(1+\alpha)(p'-1)$, we obtain
\begin{equation*}
 |u(y,s)-u(x,t)|\le Cr^{1+(1+\alpha)(p'-1)}
            +Cr^{p'-\alpha(2-p')+\alpha}
 \le Cr^{1+(1+\alpha)(p'-1)}.
\end{equation*}
Finally, by the continuity of $Du$ and $u_t$, the equation
$\Delta_pu(\cdot,s)=u_t(\cdot,s)$ holds in the weak sense for
every $s$. Thus, applying \eqref{lip} in $B_{2r}(x)$ at time $s$,
we have
\begin{equation*}
 \sup_{B_r(x)}|Du(\cdot,s)|
 \le C\left(\frac{r^{1+(1+\alpha)(p'-1)}}{r}+(r^{1+\alpha})^{p'-1}\right)
 \le Cr^{(1+\alpha)(p'-1)}.
 \qedhere
\end{equation*}
\end{proof}
%
%
\section{Time regularity of the gradient and blow-up limits}
\label{sec:profiles}

In \cite[Theorem~1.2]{LLYZ}, the time regularity of $Du$ was
obtained by combining the H\"older continuity of $Du$ in $x$
with the Lipschitz continuity of $u$ in $t$. By
Theorem~\ref{main}, we can now estimate the $C^\alpha$-seminorm
of $u(\cdot,t)-u(\cdot,s)$ and thus improve the H\"older exponent
of $Du$ in $t$.
\begin{corollary}\label{cor:timegradient}
Let $u$ and $\alpha$ be as in Theorem~\ref{main}. Then for all
$(x,t),(y,s)\in Q_{1/2}$, we have
\begin{equation}\label{eq:timegradient}
 |Du(x,t)-Du(y,s)|\le C\left(|x-y|^{p'-1}
                      +|t-s|^{\frac{p'-1}{p'-\alpha}}\right).
\end{equation}
Here $C>0$ depends only on $n$, $p$ and $M_0$. In particular, we have
$\frac{p'-1}{p'-\alpha}>\frac{p'-1}{p'}=\frac1p$.
\end{corollary}
\begin{proof}
By \eqref{basic} and \eqref{lip}, $[Du(\cdot,t)]_{C^{p'-1}(B_{5/8})}$
is uniformly bounded for $-(5/8)^2<t\le0$. Hence it suffices to
consider the case $x=y$ and $s\ne t$. It follows from
\eqref{eq:vertical} and \eqref{holder}, proved in $Q_{5/8}$, that
\begin{equation*}
 [u(\cdot,t)-u(\cdot,s)]_{C^\alpha(B_{5/8})}
 \le \int_{\min\{s,t\}}^{\max\{s,t\}}
       [u_t(\cdot,\tau)]_{C^\alpha(B_{5/8})}\,d\tau
 \le C|t-s| .
\end{equation*}
Let $e\in\mathbb{R}^n$ be a unit vector and $0<\ell\le1/8$. By the H\"older
continuity of $Du$ in $x$ and the above estimate, we have
\begin{align*}
 &\left|(Du(x,t)-Du(x,s))\cdot e\right| \\
 &\quad\le\frac{|u(x+\ell e,t)-u(x+\ell e,s)-u(x,t)+u(x,s)|}{\ell}
                  +C\ell^{p'-1}\\
 &\quad\le C\left(|t-s|\ell^{\alpha-1}+\ell^{p'-1}\right).
\end{align*}
If $|t-s|^{1/(p'-\alpha)}\le1/8$, then taking
$\ell=|t-s|^{1/(p'-\alpha)}$, we obtain \eqref{eq:timegradient}
for $x=y$. Otherwise, the desired estimate follows directly from
\eqref{basic}.
\end{proof}

Let us see how \eqref{eq:timegradient} applies to the rescaling
of $u$ at a point $(x_0,t_0)$ where $Du(x_0,t_0)=0$. Under the scaling $(y,s)\mapsto(ry,r^{p'}s)$,
the term $|t-s|^{1/p}$ in \eqref{timegrad} gives a factor
$r^{p'/p}=r^{p'-1}$, which is exactly the factor by which we
divide the gradient. Since $(p'-1)/(p'-\alpha)>1/p$, it follows
from \eqref{eq:timegradient} that the gradient of any limiting
function is independent of $s$.

\begin{proposition}\label{prop:profiles}
Let $u$ be a locally bounded weak solution to \eqref{eq:p} in an
open neighborhood of $(x_0,t_0)$ in $\mathbb{R}^{n+1}$. Suppose that
$Du(x_0,t_0)=0$. For $r>0$, set
\begin{equation*}
 u_r(y,s)=\frac{u(x_0+ry,t_0+r^{p'}s)-u(x_0,t_0)}{r^{p'}} .
\end{equation*}
Then for any sequence $r_j\to 0$, there exists a subsequence
of $\{u_{r_j}\}$ converging in $C^1_{\rm loc}(\mathbb{R}^n\times\mathbb{R})$ to
a function of the form
\begin{equation*}
 P(y)+u_t(x_0,t_0)s,
\end{equation*}
where
\begin{equation}\label{eq:profile}
 \Delta_pP=u_t(x_0,t_0)\ \text{in }\mathbb{R}^n,\quad
 P(0)=0,\quad DP(0)=0,\quad |P(y)|\le C|y|^{p'} .
\end{equation}
Moreover, if $u_t(x_0,t_0)=0$, then $u_r\to0$ in
$C^1_{\rm loc}(\mathbb{R}^n\times\mathbb{R})$ as $r\to 0$. If $n=1$, then
$u_r$ converges without passing to a subsequence and
\begin{equation*}
 P(y)=\operatorname{sgn}\bigl(u_t(x_0,t_0)\bigr)
             |u_t(x_0,t_0)|^{p'-1}\frac{|y|^{p'}}{p'} .
\end{equation*}
\end{proposition}
\begin{proof}
Fix a compact subset of $\mathbb{R}^n\times\mathbb{R}$. For sufficiently small
$r>0$, $u_r$ is well defined on this set. Applying
Theorem~\ref{main} and Corollary~\ref{cor:timegradient} in a
neighborhood of $(x_0,t_0)$, we obtain
\begin{align*}
 |\partial_su_r(y,s)-u_t(x_0,t_0)|
 &= |u_t(x_0+ry,t_0+r^{p'}s)-u_t(x_0,t_0)|\le C r^\alpha,\\
 |D_yu_r(y,s)-D_yu_r(y,0)|
 &\le C r^{1-p'}(r^{p'})^{\frac{p'-1}{p'-\alpha}}
  = C r^{\frac{\alpha(p'-1)}{p'-\alpha}} .
\end{align*}
Here $C$ may depend on the compact set under consideration.

On the other hand, since $Du(x_0,t_0)=0$ and
$D_yu_r(y,0)=r^{1-p'}Du(x_0+ry,t_0)$, by \eqref{lip} we have
$|D_yu_r(y,0)|\le C|y|^{p'-1}$ whenever $x_0+ry$ belongs to
a fixed small ball centered at $x_0$. Integrating along the line
segment joining $0$ and $y$ and using $u_r(0,0)=0$, we obtain
$|u_r(y,0)|\le C|y|^{p'}$ with $C$ independent of $r$ and $y$.

By \eqref{lip}, $D_yu_r(\cdot,0)$ is locally uniformly H\"older
continuous with exponent $p'-1$. Hence, by the Arzel\`a--Ascoli
theorem and a diagonal argument, there exists a subsequence, still
denoted by $\{u_{r_j}\}$, such that $u_{r_j}(\cdot,0)\to P$ in
$C^1_{\rm loc}(\mathbb{R}^n)$ for some $P$. Since
\begin{equation*}
 u_r(y,s)-u_r(y,0)=\int_0^s\partial_\tau u_r(y,\tau)\,d\tau,
\end{equation*}
the above estimates of $\partial_s u_r$ and $D_yu_r$ imply that
$u_{r_j}(y,s)\to P(y)+u_t(x_0,t_0)s$ in
$C^1_{\rm loc}(\mathbb{R}^n\times\mathbb{R})$. As in the proof of Corollary~\ref{zeros}, the continuity of $Du$
and $u_t$ gives $\Delta_p u(\cdot,t_0)=u_t(\cdot,t_0)$ in the weak
sense. Rescaling at $t_0$ and passing to the limit in the weak
formulation of $\Delta_p u_{r_j}(\cdot,0)=u_t(x_0+r_j\,\cdot,t_0)$,
we obtain \eqref{eq:profile}.

If $u_t(x_0,t_0)=0$, applying Corollary~\ref{zeros} with radius $rR$
at $t=t_0$, we have
\begin{equation*}
 \sup_{B_R}|u_r(\cdot,0)|\le
 C R^{1+(1+\alpha)(p'-1)}r^{\alpha(p'-1)}
\end{equation*}
for any fixed $R>0$ and sufficiently small $r>0$. Letting $r\to0$,
we see that $P=0$. If $n=1$, integrating the equation in
\eqref{eq:profile} and using $P'(0)=0$, we have
$|P'|^{p-2}P'=u_t(x_0,t_0)y$. Integrating once more and using
$P(0)=0$, we obtain the desired formula for $P$. In either case,
the limit is independent of the choice of the subsequence, which
completes the proof.
\end{proof}

\begin{remark}
For $n\ge2$ and $u_t(x_0,t_0)=1$, both $|y_1|^{p'}/p'$ and
$n^{1-p'}|y|^{p'}/p'$ satisfy \eqref{eq:profile}. These profiles
arise from different solutions. Whether the limit is unique at a
given point of a fixed solution when $n\ge2$ and $u_t(x_0,t_0)\ne0$
does not follow from \eqref{eq:profile} alone.
\end{remark}
%
%
\section{A counterexample to twice differentiability in time}\label{sec:wave}

Recall that for the solution in \eqref{eq:drift}, $Du$ vanishes on
the fixed hyperplane $\{x_1=0\}$ and $u_t\equiv1$. We now construct
a solution for which $Du$ vanishes on the moving hyperplane
$\{x_1=t\}$. In this case, $u_t$ is strictly positive on the
hyperplane, but $u_{tt}$ does not exist there.

\begin{proposition}\label{wave}
Let $n\ge1$ and $p>2$. There exists a locally bounded weak solution
$u$ to \eqref{eq:p} with $u_t>0$ in a neighborhood of the origin
such that
\begin{equation*}
 \lim_{h\to0}\frac{u_t(0,h)-u_t(0,0)}{h}=+\infty.
\end{equation*}
For this solution, $u_t$ is $(p'-1)$-H\"older continuous in $x$
and $t$ near the origin, with no larger exponent in either variable.
\end{proposition}
\begin{proof}
Let us look for a solution of the form $u(x,t)=x_1-g(x_1-t)$.
Since $u_t(x,t)=g'(x_1-t)$, it suffices to find a function $g$
satisfying $|1-g'|^{p-2}(1-g')=g$. In order to have $Du(0,0)=0$,
we prescribe $g(0)=0$.

To this end, let $g$ be the inverse function of
\begin{equation*}
 y\longmapsto\int_0^y
       \frac{1}{1-\operatorname{sgn}(\sigma)|\sigma|^{p'-1}}\,d\sigma,
 \quad -\infty<y<1 .
\end{equation*}
Here we take $\operatorname{sgn}(0)=0$. Since the integrand is positive,
the above function is strictly increasing. Moreover, the integral
tends to $+\infty$ as $y\to 1$ and to $-\infty$ as
$y\to-\infty$. Indeed, the integrand is asymptotic to $(p-1)/(1-y)$
as $y\to 1$ and to $|y|^{1-p'}$ as $y\to-\infty$. Hence
$g\in C^1(\mathbb{R})$, $g(0)=0$ and
\begin{equation*}
 g'=1-\operatorname{sgn}(g)|g|^{p'-1}>0 .
\end{equation*}
Now we set
\begin{equation}\label{explicit}
 u(x,t)=x_1-g(x_1-t).
\end{equation}
By a direct calculation, we have
\begin{align*}
 Du(x,t)&=\operatorname{sgn}\bigl(g(x_1-t)\bigr)|g(x_1-t)|^{p'-1}e_1,\\
 |Du|^{p-2}Du&=g(x_1-t)e_1,\\
 \operatorname{div}\bigl(|Du|^{p-2}Du\bigr)&=g'(x_1-t)=u_t(x,t).
\end{align*}
Since $|Du|^{p-2}Du$ is continuously differentiable across
$\{x_1=t\}$, it follows that $u$ is a weak solution to \eqref{eq:p}
in $\mathbb{R}^n\times\mathbb{R}$.

We next show that $u$ is not twice differentiable in $t$ at $(0,0)$.
Since $g'(0)=1$ and $g(0)=0$, we have $g(-h)=-h+o(|h|)$. Thus,
by the monotonicity of $g$,
\begin{align*}
 u_t(0,h)&=1+\operatorname{sgn}(h)|h|^{p'-1}(1+o(1)),\\
 \frac{u_t(0,h)-u_t(0,0)}h
 &=|h|^{p'-2}(1+o(1))\longrightarrow+\infty .
\end{align*}
In particular, $u_{tt}(0,0)$ does not exist. Integrating the first
expansion with respect to $h$ on either side of $0$, we also obtain
\begin{align*}
 u(0,h)&=h+\frac{|h|^{p'}}{p'}+o(|h|^{p'}),\\
 \frac{u(0,h)+u(0,-h)-2u(0,0)}{h^2}
 &\sim \frac{2}{p'}|h|^{p'-2} .
\end{align*}
Similarly, taking $t=0$, we have $|u_t(x,0)-1|\sim|x_1|^{p'-1}$
as $x_1\to0$. On the other hand, since $g$ is locally Lipschitz
continuous and $y\mapsto\operatorname{sgn}(y)|y|^{p'-1}$ is
$(p'-1)$-H\"older continuous, so is $u_t(x,t)=g'(x_1-t)$ locally
in both $x$ and $t$. By translation, the same calculation applies
at every point of $\{x_1=t\}$.
\end{proof}

\begin{remark}
We conclude by considering the distributional time derivative
of $u_t$ for the solution in \eqref{explicit}. For $x_1\ne t$,
it follows from $g(0)=0$ and $g'(0)=1$ that, as $x_1-t\to0$,
\begin{equation*}
 u_{tt}(x,t)=(p'-1)|g(x_1-t)|^{p'-2}g'(x_1-t)
 \sim(p'-1)|x_1-t|^{p'-2} .
\end{equation*}
Since $0<2-p'<1$, this function is locally integrable. Integrating
by parts on either side of $t=x_1$, we see that the boundary
terms cancel by continuity of $u_t$. Thus the above formula also
gives the distributional derivative of $u_t$ in $t$.

In particular, in any bounded open neighborhood of a point on
$\{x_1=t\}$, we have
\begin{equation*}
 u_{tt}\in L^r_{\rm loc}
 \quad\Longleftrightarrow\quad 1\le r<\frac{1}{2-p'}
 \quad (1\le r\le\infty).
\end{equation*}
Indeed, for $1\le r<\infty$, the change of variables $\xi=x_1-t$
reduces the question to the finiteness of
$\int_0^\delta \xi^{r(p'-2)}\,d\xi$.
At $r=1/(2-p')$ the integral diverges logarithmically.
Thus, for $p\ge3$, one cannot expect an interior $L^2$-estimate
for $u_{tt}$ in general.
\end{remark}

\section*{Declaration on the use of generative AI}
The authors formulated the problem and directed the research. 
This work was motivated by the question of how much regularity 
in time one can obtain beyond the local Lipschitz continuity
established in \cite{LLYZ}.
More specifically, the authors asked whether $u_t$ is locally
H\"older continuous in space and time for every $p>2$ and
whether $u$ is twice differentiable in time.

The authors used ChatGPT (OpenAI) to generate and refine proofs.
In particular, it helped derive the energy estimates for truncations
of $u_t$ in Section~\ref{sec:energy}, develop the argument in
Section~\ref{sec:one} for estimating the oscillation of $u_t$ when
it changes sign and construct the travelling wave in
Proposition~\ref{wave}.
The authors selected the approaches to pursue, reviewed the arguments
and revised the statements and proofs. ChatGPT was also used to
check calculations, search the literature and draft and edit the
manuscript. The authors take full responsibility for the contents
of the paper.

\bibliographystyle{abbrv}
\bibliography{KY27_literature}

@article{ATU,
  author = {Ara{\'u}jo, D. J. and Teixeira, E. V. and Urbano, J. M.},
  title = {A proof of the {$C^{p'}$}-regularity conjecture in the plane},
  journal = {Adv. Math.},
  volume = {316},
  pages = {541--553},
  year = {2017},
  doi = {10.1016/j.aim.2017.06.027},
  note = {Amended version at \href{https://arxiv.org/abs/1901.03827}{arXiv:1901.03827}}
}

@book{DiB,
  author = {DiBenedetto, E.},
  title = {Degenerate Parabolic Equations},
  series = {Universitext},
  publisher = {Springer-Verlag},
  address = {New York},
  year = {1993},
  doi = {10.1007/978-1-4612-0895-2}
}

@article{DF,
  author = {DiBenedetto, E. and Friedman, A.},
  title = {{H\"older} estimates for nonlinear degenerate parabolic systems},
  journal = {J. Reine Angew. Math.},
  volume = {357},
  pages = {1--22},
  year = {1985},
  doi = {10.1515/crll.1985.357.1}
}

@article{FPS,
  author = {Feng, Y. and Parviainen, M. and Sarsa, S.},
  title = {On the second-order regularity of solutions to the parabolic {$p$}-{Laplace} equation},
  journal = {J. Evol. Equ.},
  volume = {22},
  number = {1},
  year = {2022},
  note = {Paper No.~6},
  doi = {10.1007/s00028-022-00760-3}
}

@article{FPS2,
  author = {Feng, Y. and Parviainen, M. and Sarsa, S.},
  title = {Second order {Sobolev} regularity results for the generalized {$p$}-parabolic equation},
  journal = {J. Funct. Anal.},
  volume = {288},
  number = {5},
  year = {2025},
  pages = {110799},
  doi = {10.1016/j.jfa.2024.110799}
}

@article{FS,
  author = {Frehse, J. and Schwarzacher, S.},
  title = {On regularity of the time derivative for degenerate parabolic systems},
  journal = {SIAM J. Math. Anal.},
  volume = {47},
  number = {5},
  pages = {3917--3943},
  year = {2015},
  doi = {10.1137/141000725}
}

@article{JLM,
  author = {Juutinen, P. and Lindqvist, P. and Manfredi, J. J.},
  title = {On the equivalence of viscosity solutions and weak solutions for a quasi-linear equation},
  journal = {SIAM J. Math. Anal.},
  volume = {33},
  number = {3},
  pages = {699--717},
  year = {2001},
  doi = {10.1137/S0036141000372179}
}

@misc{LL,
  author = {Lee, Se-Chan and Lee, Taehun},
  title = {The {$C^{p'}$}-regularity conjecture near {$p=2$}},
  howpublished = {Preprint available at \href{https://arxiv.org/abs/2609.09966}{arXiv:2609.09966}},
  year = {2026},
  eprint = {2609.09966},
  archivePrefix = {arXiv},
  primaryClass = {math.AP}
}

@misc{LLYZ,
  author = {Lee, Se-Chan and Lian, Yuanyuan and Yun, Hyungsung and Zhang, Kai},
  title = {Time derivative estimates for parabolic {$p$}-{Laplace} equations and applications to optimal regularity},
  howpublished = {Preprint available at \href{https://arxiv.org/abs/2503.04384}{arXiv:2503.04384}},
  year = {2025},
  eprint = {2503.04384},
  archivePrefix = {arXiv},
  primaryClass = {math.AP}
}

@misc{LO,
  author = {Lee, Taehun and Oh, Jehan},
  title = {Proof of the {$C^{p'}$}-regularity conjecture},
  howpublished = {Preprint available at \href{https://arxiv.org/abs/2612.21067v1}{arXiv:2612.21067v1}},
  year = {2026},
  eprint = {2612.21067v1},
  archivePrefix = {arXiv},
  primaryClass = {math.AP}
}

@misc{EHexagon,
  key = {Hexagon},
  title = {The {$C^{p'}$}-conjecture},
  howpublished = {Hexagon preprint \href{https://hexagonmath.org/pdf/2612.01798v1}{2612.01798v1}},
  year = {2026},
  note = {Contributed by L.~Behn, C.~De~Filippis, L.~Diening, T.~Kuusi, G.~Mingione, and S.~Nowak},
  eprint = {2612.01798v1},
  archivePrefix = {Hexagon}
}

@misc{ELee34,
  author = {Lee, Taehun},
  title = {Sharp gradient estimates for the {$p$}-{Poisson} equation in dimensions three and four},
  howpublished = {Preprint available at \href{https://arxiv.org/abs/2612.41220}{arXiv:2612.41220}},
  year = {2026},
  eprint = {2612.41220},
  archivePrefix = {arXiv},
  primaryClass = {math.AP}
}

@misc{Lind,
  author = {Lindqvist, P.},
  title = {On the time derivative in a quasilinear equation},
  howpublished = {Skr. K. Nor. Vidensk. Selsk., no.~2, 1--7},
  year = {2008},
  note = {\href{https://arxiv.org/abs/1601.01563}{arXiv:1601.01563}},
  eprint = {1601.01563},
  archivePrefix = {arXiv}
}

@article{Moser,
  author = {Moser, J.},
  title = {A {Harnack} inequality for parabolic differential equations},
  journal = {Comm. Pure Appl. Math.},
  volume = {17},
  number = {1},
  pages = {101--134},
  note = {Correction in \emph{Comm. Pure Appl. Math.} \textbf{20} (1967), no.~1, 231--236},
  year = {1964},
  doi = {10.1002/cpa.3160170106}
}

@article{AR,
  author = {Alikakos, N. D. and Rostamian, R.},
  title = {Gradient estimates for degenerate diffusion equations {II}},
  journal = {Proc. Roy. Soc. Edinburgh Sect. A},
  volume = {91},
  number = {3-4},
  pages = {335--346},
  year = {1982},
  doi = {10.1017/S0308210500017546}
}

@article{AE,
  author = {Alikakos, N. D. and Evans, L. C.},
  title = {Continuity of the gradient for weak solutions of a degenerate parabolic equation},
  journal = {J. Math. Pures Appl. (9)},
  volume = {62},
  number = {3},
  pages = {253--268},
  year = {1983}
}

@article{DF84,
  author = {DiBenedetto, E. and Friedman, A.},
  title = {Regularity of solutions of nonlinear degenerate parabolic systems},
  journal = {J. Reine Angew. Math.},
  volume = {349},
  pages = {83--128},
  year = {1984},
  doi = {10.1515/crll.1984.349.83}
}

@article{W,
  author = {Wiegner, M.},
  title = {On {$C^\alpha$}-regularity of the gradient of solutions of degenerate parabolic systems},
  journal = {Ann. Mat. Pura Appl. (4)},
  volume = {145},
  pages = {385--405},
  year = {1986},
  doi = {10.1007/BF01790549}
}

@article{DiB86,
  author = {DiBenedetto, E.},
  title = {On the local behaviour of solutions of degenerate parabolic equations with measurable coefficients},
  journal = {Ann. Sc. Norm. Super. Pisa Cl. Sci. (4)},
  volume = {13},
  number = {3},
  pages = {487--535},
  year = {1986},
  url = {https://www.numdam.org/item/ASNSP_1986_4_13_3_487_0/}
}

@article{DGV,
  author = {DiBenedetto, E. and Gianazza, U. and Vespri, V.},
  title = {{Harnack} estimates for quasi-linear degenerate parabolic differential equations},
  journal = {Acta Math.},
  volume = {200},
  number = {2},
  pages = {181--209},
  year = {2008},
  doi = {10.1007/s11511-008-0026-3}
}

@article{IJS,
  author = {Imbert, C. and Jin, T. and Silvestre, L.},
  title = {{H\"older} gradient estimates for a class of singular or degenerate parabolic equations},
  journal = {Adv. Nonlinear Anal.},
  volume = {8},
  number = {1},
  pages = {845--867},
  year = {2019},
  doi = {10.1515/anona-2016-0197}
}

@misc{MWZ,
  author = {Ma, Dongjing and Wang, Peihe and Zhu, Hua},
  title = {The {$C^{p'}$}-regularity conjecture at large exponents},
  howpublished = {Preprint available at \href{https://arxiv.org/abs/2612.05326}{arXiv:2612.05326}},
  year = {2026},
  eprint = {2612.05326},
  archivePrefix = {arXiv},
  primaryClass = {math.AP}
}

@article{DTU14,
  author = {Teixeira, E. V. and Urbano, J. M.},
  title = {A geometric tangential approach to sharp regularity for degenerate evolution equations},
  journal = {Anal. PDE},
  volume = {7},
  number = {3},
  pages = {733--744},
  year = {2014},
  doi = {10.2140/apde.2014.7.733}
}

@misc{DLZ26,
  author = {Li, Yan and Zhao, Zhiwen},
  title = {{H\"older} regularity for parabolic {$p$}-{Laplace} systems with finitely integrable forcing},
  howpublished = {Preprint available at \href{https://arxiv.org/abs/2612.04064}{arXiv:2612.04064}},
  year = {2026},
  eprint = {2612.04064},
  archivePrefix = {arXiv},
  primaryClass = {math.AP}
}

@article{DAM07,
  author = {Acerbi, E. and Mingione, G.},
  title = {Gradient estimates for a class of parabolic systems},
  journal = {Duke Math. J.},
  volume = {136},
  number = {2},
  pages = {285--320},
  year = {2007},
  doi = {10.1215/S0012-7094-07-13623-8}
}

@article{DABDM26,
  author = {Andrade, P. and B{\"o}gelein, V. and Duzaar, F. and Moring, K.},
  title = {{Calder{\'o}n--Zygmund} estimates for parabolic {$p$}-{Laplacian} systems with non-divergence form right-hand sides},
  journal = {Ric. Mat.},
  volume = {75},
  number = {4},
  pages = {2457--2490},
  year = {2026},
  doi = {10.1007/s11587-026-01137-1}
}

@article{DAM26,
  author = {Andrade, P. and Moring, K.},
  title = {{Calder{\'o}n--Zygmund} estimates for parabolic systems with {$p$}-growth and non-divergence data},
  journal = {Calc. Var. Partial Differential Equations},
  volume = {65},
  number = {11},
  note = {Paper No.~276},
  year = {2026},
  doi = {10.1007/s00526-026-03448-5}
}

@article{DKM13,
  author = {Kuusi, T. and Mingione, G.},
  title = {Gradient regularity for nonlinear parabolic equations},
  journal = {Ann. Sc. Norm. Super. Pisa Cl. Sci. (5)},
  volume = {12},
  number = {4},
  pages = {755--822},
  year = {2013},
  doi = {10.2422/2036-2145.201103_006}
}

@article{DKM14R,
  author = {Kuusi, T. and Mingione, G.},
  title = {{Riesz} potentials and nonlinear parabolic equations},
  journal = {Arch. Ration. Mech. Anal.},
  volume = {212},
  number = {3},
  pages = {727--780},
  year = {2014},
  doi = {10.1007/s00205-013-0695-8}
}

@article{DDZ22,
  author = {Dong, H. and Zhu, H.},
  title = {Gradient estimates for singular parabolic {$p$}-{Laplace} type equations with measure data},
  journal = {Calc. Var. Partial Differential Equations},
  volume = {61},
  number = {3},
  note = {Paper No.~86},
  year = {2022},
  doi = {10.1007/s00526-022-02189-5}
}

@article{DKM14L,
  author = {Kuusi, T. and Mingione, G.},
  title = {Borderline gradient continuity for nonlinear parabolic systems},
  journal = {Math. Ann.},
  volume = {360},
  number = {3-4},
  pages = {937--993},
  year = {2014},
  doi = {10.1007/s00208-014-1055-1}
}

@article{DBDGL,
  author = {B{\"o}gelein, V. and Duzaar, F. and Gianazza, U. and Liao, N.},
  title = {Regularity theory for sub-critical {$p$}-parabolic systems with measurable coefficients},
  journal = {J. Funct. Anal.},
  volume = {292},
  number = {4},
  pages = {111746},
  year = {2027},
  doi = {10.1016/j.jfa.2026.111746},
  note = {\href{https://doi.org/10.1016/j.jfa.2026.111746}{Published online in 2026}}
}

@article{DBDGLS26,
  author = {B{\"o}gelein, V. and Duzaar, F. and Gianazza, U. and Liao, N. and Scheven, C.},
  title = {{Schauder} estimates for parabolic {$p$}-{Laplace} systems},
  journal = {J. Lond. Math. Soc. (2)},
  volume = {113},
  number = {3},
  note = {Paper No.~e70463},
  year = {2026},
  doi = {10.1112/jlms.70463}
}

@article{DS25,
  author = {Strunk, M.},
  title = {Gradient regularity for a class of doubly nonlinear parabolic partial differential equations},
  journal = {NoDEA Nonlinear Differential Equations Appl.},
  volume = {32},
  note = {Paper No.~66},
  year = {2025},
  doi = {10.1007/s00030-025-01076-0}
}

@article{DOSS24,
  author = {Ok, J. and Scilla, G. and Stroffolini, B.},
  title = {Regularity theory for parabolic systems with {Uhlenbeck} structure},
  journal = {J. Math. Pures Appl. (9)},
  volume = {182},
  pages = {116--163},
  year = {2024},
  doi = {10.1016/j.matpur.2023.12.003}
}

@article{DKKM23,
  author = {Kim, W. and Kinnunen, J. and Moring, K.},
  title = {Gradient higher integrability for degenerate parabolic double-phase systems},
  journal = {Arch. Ration. Mech. Anal.},
  volume = {247},
  note = {Paper No.~79},
  year = {2023},
  doi = {10.1007/s00205-023-01918-0}
}

@article{DK25,
  author = {Kim, W.},
  title = {{Calder{\'o}n--Zygmund} type estimate for the singular parabolic double-phase system},
  journal = {J. Math. Anal. Appl.},
  volume = {551},
  number = {1},
  pages = {129593},
  year = {2025},
  doi = {10.1016/j.jmaa.2025.129593}
}

@misc{DOh26,
  author = {Oh, Jehan},
  title = {Gradient regularity without gap conditions for parabolic double phase systems with coefficients depending only on time},
  howpublished = {Preprint available at \href{https://arxiv.org/abs/2611.13529}{arXiv:2611.13529}},
  year = {2026},
  eprint = {2611.13529},
  archivePrefix = {arXiv},
  primaryClass = {math.AP}
}

@misc{DHLZ26,
  author = {Hao, Xia and Li, Yan and Zhao, Zhiwen},
  title = {Regularity for solutions to inhomogeneous degenerate parabolic {$p$}-{Laplace} equations},
  howpublished = {Preprint available at \href{https://arxiv.org/abs/2610.01724}{arXiv:2610.01724}},
  year = {2026},
  eprint = {2610.01724},
  archivePrefix = {arXiv},
  primaryClass = {math.AP}
}

@article{EUr,
  author = {Ural'tseva, N. N.},
  title = {Degenerate quasilinear elliptic systems},
  journal = {Zap. Nauchn. Sem. Leningrad. Otdel. Mat. Inst. Steklov. (LOMI)},
  volume = {7},
  pages = {184--222},
  year = {1968},
  note = {In Russian}
}

@article{EUh,
  author = {Uhlenbeck, K.},
  title = {Regularity for a class of non-linear elliptic systems},
  journal = {Acta Math.},
  volume = {138},
  number = {3-4},
  pages = {219--240},
  year = {1977},
  doi = {10.1007/BF02392316}
}

@article{EEv,
  author = {Evans, L. C.},
  title = {A new proof of local {$C^{1,\alpha}$} regularity for solutions of certain degenerate elliptic {P.D.E.}},
  journal = {J. Differential Equations},
  volume = {45},
  number = {3},
  pages = {356--373},
  year = {1982},
  doi = {10.1016/0022-0396(82)90033-X}
}

@article{ELe,
  author = {Lewis, J. L.},
  title = {Regularity of the derivatives of solutions to certain degenerate elliptic equations},
  journal = {Indiana Univ. Math. J.},
  volume = {32},
  number = {6},
  pages = {849--858},
  year = {1983},
  doi = {10.1512/iumj.1983.32.32058}
}

@article{EDiB,
  author = {DiBenedetto, E.},
  title = {{$C^{1+\alpha}$} local regularity of weak solutions of degenerate elliptic equations},
  journal = {Nonlinear Anal.},
  volume = {7},
  number = {8},
  pages = {827--850},
  year = {1983},
  doi = {10.1016/0362-546X(83)90061-5}
}

@article{ETo,
  author = {Tolksdorf, P.},
  title = {Regularity for a more general class of quasilinear elliptic equations},
  journal = {J. Differential Equations},
  volume = {51},
  number = {1},
  pages = {126--150},
  year = {1984},
  doi = {10.1016/0022-0396(84)90105-0}
}

@article{EIM,
  author = {Iwaniec, T. and Manfredi, J. J.},
  title = {Regularity of {$p$}-harmonic functions on the plane},
  journal = {Rev. Mat. Iberoam.},
  volume = {5},
  number = {1},
  pages = {1--19},
  year = {1989},
  doi = {10.4171/RMI/82}
}

@article{EBK,
  author = {Baernstein, II, A. and Kovalev, L. V.},
  title = {On {H\"older} regularity for elliptic equations of non-divergence type in the plane},
  journal = {Ann. Sc. Norm. Super. Pisa Cl. Sci. (5)},
  volume = {4},
  number = {2},
  pages = {295--317},
  year = {2005},
  doi = {10.2422/2036-2145.2005.2.04}
}

@article{ETei,
  author = {Teixeira, E. V.},
  title = {Regularity for quasilinear equations on degenerate singular sets},
  journal = {Math. Ann.},
  volume = {358},
  number = {1-2},
  pages = {241--256},
  year = {2014},
  doi = {10.1007/s00208-013-0959-5}
}

@article{ELL,
  author = {Lindgren, E. and Lindqvist, P.},
  title = {Regularity of the {$p$}-{Poisson} equation in the plane},
  journal = {J. Anal. Math.},
  volume = {132},
  pages = {217--228},
  year = {2017},
  doi = {10.1007/s11854-017-0019-2}
}

@article{EATU,
  author = {Ara{\'u}jo, D. J. and Teixeira, E. V. and Urbano, J. M.},
  title = {Towards the {$C^{p'}$}-regularity conjecture in higher dimensions},
  journal = {Int. Math. Res. Not. IMRN},
  volume = {2018},
  number = {20},
  pages = {6481--6495},
  year = {2018},
  doi = {10.1093/imrn/rnx068}
}

@article{EAZ,
  author = {Ara{\'u}jo, D. J. and Zhang, L.},
  title = {Optimal {$C^{1,\alpha}$} estimates for a class of elliptic quasilinear equations},
  journal = {Commun. Contemp. Math.},
  volume = {22},
  number = {5},
  pages = {1950014},
  year = {2020},
  doi = {10.1142/S0219199719500147}
}

@article{EPRS,
  author = {Pimentel, E. A. and Rampasso, G. C. and Santos, M. S.},
  title = {Improved regularity for the {$p$}-{Poisson} equation},
  journal = {Nonlinearity},
  volume = {33},
  number = {6},
  pages = {3050--3061},
  year = {2020},
  doi = {10.1088/1361-6544/ab7d21}
}

@article{EDS,
  author = {da Silva, G.},
  title = {A new proof of the {$C^{p'}$}-conjecture in the plane via a priori estimates},
  journal = {J. Differential Equations},
  volume = {460},
  pages = {114058},
  year = {2026},
  doi = {10.1016/j.jde.2025.114058}
}

@misc{ESTU,
  author = {Sobral, A. and Teixeira, E. V. and Urbano, J. M.},
  title = {Qualitative-to-quantitative regularity for degenerate equations},
  howpublished = {Preprint available at \href{https://arxiv.org/abs/2610.13137}{arXiv:2610.13137}},
  year = {2026},
  eprint = {2610.13137},
  archivePrefix = {arXiv},
  primaryClass = {math.AP}
}

@misc{EOh,
  author = {Oh, J.},
  title = {Optimal gradient regularity and the {$C^{p'}$}-regularity conjecture under axial symmetry},
  howpublished = {Preprint available at \href{https://arxiv.org/abs/2612.09332v3}{arXiv:2612.09332v3}},
  year = {2026},
  eprint = {2612.09332v3},
  archivePrefix = {arXiv},
  primaryClass = {math.AP}
}

@misc{EOhNear,
  author = {Oh, J.},
  title = {Sharp regularity of {$p$}-harmonic functions near {$p=2$}},
  howpublished = {Preprint available at \href{https://arxiv.org/abs/2612.13058v2}{arXiv:2612.13058v2}},
  year = {2026},
  eprint = {2612.13058v2},
  archivePrefix = {arXiv},
  primaryClass = {math.AP}
}

@misc{EMWZ,
  author = {Ma, D. and Wang, P. and Zhu, H.},
  title = {The {$C^{p'}$}-regularity conjecture and the strict {H\"older} exponent gap},
  howpublished = {Preprint available at \href{https://arxiv.org/abs/2612.14421}{arXiv:2612.14421}},
  year = {2026},
  eprint = {2612.14421},
  archivePrefix = {arXiv},
  primaryClass = {math.AP}
}

@misc{EBDN,
  author = {Behn, L. and Diening, L. and Nowak, S.},
  title = {On gradient regularity of {$p$}-harmonic functions and the {$C^{p'}$}-conjecture},
  howpublished = {Preprint available at \href{https://arxiv.org/abs/2612.21231v2}{arXiv:2612.21231v2}},
  year = {2026},
  eprint = {2612.21231v2},
  archivePrefix = {arXiv},
  primaryClass = {math.AP}
}

@article{GBG13,
  author = {Banerjee, A. and Garofalo, N.},
  title = {Gradient bounds and monotonicity of the energy for some nonlinear singular diffusion equations},
  journal = {Indiana Univ. Math. J.},
  volume = {62},
  number = {2},
  pages = {699--736},
  year = {2013},
  doi = {10.1512/iumj.2013.62.4969}
}

@article{GBG15,
  author = {Banerjee, A. and Garofalo, N.},
  title = {{Modica} type gradient estimates for an inhomogeneous variant of the normalized {$p$}-{Laplacian} evolution},
  journal = {Nonlinear Anal.},
  volume = {121},
  pages = {458--468},
  year = {2015},
  doi = {10.1016/j.na.2015.02.003}
}

@article{GBGDir,
  author = {Banerjee, A. and Garofalo, N.},
  title = {On the {Dirichlet} boundary value problem for the normalized {$p$}-{Laplacian} evolution},
  journal = {Commun. Pure Appl. Anal.},
  volume = {14},
  number = {1},
  pages = {1--21},
  year = {2015},
  doi = {10.3934/cpaa.2015.14.1}
}

@article{GJS,
  author = {Jin, T. and Silvestre, L.},
  title = {{H\"older} gradient estimates for parabolic homogeneous {$p$}-{Laplacian} equations},
  journal = {J. Math. Pures Appl. (9)},
  volume = {108},
  number = {1},
  pages = {63--87},
  year = {2017},
  doi = {10.1016/j.matpur.2016.10.010}
}

@article{GAP,
  author = {Attouchi, A. and Parviainen, M.},
  title = {{H\"older} regularity for the gradient of the inhomogeneous parabolic normalized {$p$}-{Laplacian}},
  journal = {Commun. Contemp. Math.},
  volume = {20},
  number = {4},
  pages = {1750035},
  year = {2018},
  doi = {10.1142/S0219199717500353}
}

@article{GAtt,
  author = {Attouchi, A.},
  title = {Local regularity for quasi-linear parabolic equations in non-divergence form},
  journal = {Nonlinear Anal.},
  volume = {199},
  pages = {112051},
  year = {2020},
  doi = {10.1016/j.na.2020.112051}
}

@article{GAR,
  author = {Attouchi, A. and Ruosteenoja, E.},
  title = {Gradient regularity for a singular parabolic equation in non-divergence form},
  journal = {Discrete Contin. Dyn. Syst.},
  volume = {40},
  number = {10},
  pages = {5955--5972},
  year = {2020},
  doi = {10.3934/dcds.2020254}
}

@article{GFZ21,
  author = {Fang, Y. and Zhang, C.},
  title = {Gradient {H\"older} regularity for parabolic normalized {$p(x,t)$}-{Laplace} equation},
  journal = {J. Differential Equations},
  volume = {295},
  pages = {211--232},
  year = {2021},
  doi = {10.1016/j.jde.2021.05.062}
}

@article{GAS,
  author = {Andrade, P. D. S. and Santos, M. S.},
  title = {Improved regularity for the parabolic normalized {$p$}-{Laplace} equation},
  journal = {Calc. Var. Partial Differential Equations},
  volume = {61},
  number = {5},
  note = {Paper No.~196},
  year = {2022},
  doi = {10.1007/s00526-022-02291-8}
}

@article{GFZ23,
  author = {Fang, Y. and Zhang, C.},
  title = {Regularity for quasi-linear parabolic equations with nonhomogeneous degeneracy or singularity},
  journal = {Calc. Var. Partial Differential Equations},
  volume = {62},
  number = {1},
  note = {Paper No.~2},
  year = {2023},
  doi = {10.1007/s00526-022-02360-y}
}

@article{GABM,
  author = {Akman, M. and Banerjee, A. and Munive, I. H.},
  title = {Borderline gradient continuity for the normalized {$p$}-parabolic operator},
  journal = {J. Geom. Anal.},
  volume = {33},
  number = {8},
  note = {Paper No.~264},
  year = {2023},
  doi = {10.1007/s12220-023-01317-7}
}

@article{GLLY,
  author = {Lee, Ki-Ahm and Lee, Se-Chan and Yun, Hyungsung},
  title = {{$C^{1,\alpha}$}-regularity for solutions of degenerate/singular fully nonlinear parabolic equations},
  journal = {J. Math. Pures Appl. (9)},
  volume = {181},
  pages = {152--189},
  year = {2024},
  doi = {10.1016/j.matpur.2023.12.002}
}

@article{GKS,
  author = {Kurkinen, T. and Siltakoski, J.},
  title = {Intrinsic {Harnack}'s inequality for a general nonlinear parabolic equation in non-divergence form},
  journal = {Potential Anal.},
  volume = {62},
  pages = {393--437},
  year = {2025},
  doi = {10.1007/s11118-024-10141-9}
}

@misc{GWZJ,
  author = {Wang, Jiangwen and Zhang, Yini and Jiang, Feida},
  title = {Asymptotically {H\"older} gradient regularity for degenerate or singular parabolic normalized {$p$}-{Laplace} equations},
  howpublished = {Preprint available at \href{https://arxiv.org/abs/2609.34855}{arXiv:2609.34855}},
  year = {2026},
  eprint = {2609.34855},
  archivePrefix = {arXiv},
  primaryClass = {math.AP}
}

@misc{GGar,
  author = {Garofalo, N.},
  title = {{H\"older} continuity of the gradient for the parabolic normalized {Finsler} {$p$}-{Laplacian}},
  howpublished = {Preprint available at \href{https://arxiv.org/abs/2612.25834}{arXiv:2612.25834}},
  year = {2026},
  eprint = {2612.25834},
  archivePrefix = {arXiv},
  primaryClass = {math.AP}
}

@article{DG,
  author = {De Giorgi, E.},
  title = {Sulla differenziabilit{\`a} e l'analiticit{\`a} delle estremali degli integrali multipli regolari},
  journal = {Mem. Accad. Sci. Torino Cl. Sci. Fis. Mat. Nat. (3)},
  volume = {3},
  pages = {25--43},
  year = {1957}
}

@article{Nash,
  author = {Nash, J.},
  title = {Continuity of solutions of parabolic and elliptic equations},
  journal = {Amer. J. Math.},
  volume = {80},
  number = {4},
  pages = {931--954},
  year = {1958},
  doi = {10.2307/2372841}
}

@article{CD88,
  author = {Chen, Y.-Z. and DiBenedetto, E.},
  title = {On the local behavior of solutions of singular parabolic equations},
  journal = {Arch. Ration. Mech. Anal.},
  volume = {103},
  number = {4},
  pages = {319--345},
  year = {1988},
  doi = {10.1007/BF00251444}
}

@article{CD92,
  author = {Chen, Y.-Z. and DiBenedetto, E.},
  title = {{H\"older} estimates of solutions of singular parabolic equations with measurable coefficients},
  journal = {Arch. Ration. Mech. Anal.},
  volume = {118},
  number = {3},
  pages = {257--271},
  year = {1992},
  doi = {10.1007/BF00387898}
}

@article{DB88,
  author = {DiBenedetto, E.},
  title = {Intrinsic {Harnack} type inequalities for solutions of certain degenerate parabolic equations},
  journal = {Arch. Ration. Mech. Anal.},
  volume = {100},
  number = {2},
  pages = {129--147},
  year = {1988},
  doi = {10.1007/BF00282201}
}

@article{DGV08,
  author = {DiBenedetto, E. and Gianazza, U. and Vespri, V.},
  title = {Subpotential lower bounds for nonnegative solutions to certain quasi-linear degenerate parabolic equations},
  journal = {Duke Math. J.},
  volume = {143},
  number = {1},
  pages = {1--15},
  year = {2008},
  doi = {10.1215/00127094-2008-013}
}

@article{DGV10,
  author = {DiBenedetto, E. and Gianazza, U. and Vespri, V.},
  title = {Forward, backward and elliptic {Harnack} inequalities for non-negative solutions to certain singular parabolic partial differential equations},
  journal = {Ann. Sc. Norm. Super. Pisa Cl. Sci. (5)},
  volume = {9},
  number = {2},
  pages = {385--422},
  year = {2010},
  doi = {10.2422/2036-2145.2010.2.06}
}

@article{Kuu,
  author = {Kuusi, T.},
  title = {{Harnack} estimates for weak supersolutions to nonlinear degenerate parabolic equations},
  journal = {Ann. Sc. Norm. Super. Pisa Cl. Sci. (5)},
  volume = {7},
  number = {4},
  pages = {673--716},
  year = {2008},
  doi = {10.2422/2036-2145.2008.4.04}
}

@book{Urb,
  author = {Urbano, J. M.},
  title = {The Method of Intrinsic Scaling},
  series = {Lecture Notes in Mathematics},
  volume = {1930},
  publisher = {Springer},
  address = {Berlin},
  year = {2008},
  doi = {10.1007/978-3-540-75932-4}
}

@article{CD89,
  author = {Chen, Y.-Z. and DiBenedetto, E.},
  title = {Boundary estimates for solutions of nonlinear degenerate parabolic systems},
  journal = {J. Reine Angew. Math.},
  volume = {395},
  pages = {102--131},
  year = {1989},
  doi = {10.1515/crll.1989.395.102}
}

@article{Lie,
  author = {Lieberman, G. M.},
  title = {Boundary and initial regularity for solutions of degenerate parabolic equations},
  journal = {Nonlinear Anal.},
  volume = {20},
  number = {5},
  pages = {551--569},
  year = {1993},
  doi = {10.1016/0362-546X(93)90038-T}
}

@article{Bog,
  author = {B{\"o}gelein, V.},
  title = {Global gradient bounds for the parabolic {$p$}-{Laplacian} system},
  journal = {Proc. Lond. Math. Soc. (3)},
  volume = {111},
  number = {3},
  pages = {633--680},
  year = {2015},
  doi = {10.1112/plms/pdv027}
}

@article{BDLS,
  author = {B{\"o}gelein, V. and Duzaar, F. and Liao, N. and Scheven, C.},
  title = {Boundary regularity for parabolic systems in convex domains},
  journal = {J. Lond. Math. Soc. (2)},
  volume = {105},
  number = {3},
  pages = {1702--1751},
  year = {2022},
  doi = {10.1112/jlms.12545}
}

@article{StrunkB,
  author = {Strunk, M.},
  title = {Boundary regularity for parabolic systems with nonstandard {$(p,q)$}-growth conditions in smooth convex domains},
  journal = {Ann. Mat. Pura Appl. (4)},
  year = {2026},
  doi = {10.1007/s10231-026-01708-x},
  note = {Published online, \href{https://doi.org/10.1007/s10231-026-01708-x}{doi:10.1007/s10231-026-01708-x}}
}

@article{AKN,
  author = {Avelin, B. and Kuusi, T. and Nystr{\"o}m, K.},
  title = {Boundary behavior of solutions to the parabolic {$p$}-{Laplace} equation},
  journal = {Anal. PDE},
  volume = {12},
  number = {1},
  pages = {1--42},
  year = {2019},
  doi = {10.2140/apde.2019.12.1}
}

@article{Av,
  author = {Avelin, B.},
  title = {Boundary behavior of solutions to the parabolic {$p$}-{Laplace} equation {II}},
  journal = {J. Funct. Anal.},
  volume = {279},
  number = {1},
  pages = {108515},
  year = {2020},
  doi = {10.1016/j.jfa.2020.108515}
}

@article{KN,
  author = {Kim, S. and Nystr{\"o}m, K.},
  title = {Higher order interpolative geometries and gradient regularity in evolutionary obstacle problems},
  journal = {J. Math. Pures Appl. (9)},
  volume = {185},
  pages = {1--46},
  year = {2024},
  doi = {10.1016/j.matpur.2024.02.006}
}

@article{KL,
  author = {Kinnunen, J. and Lewis, J. L.},
  title = {Higher integrability for parabolic systems of {$p$}-{Laplacian} type},
  journal = {Duke Math. J.},
  volume = {102},
  number = {2},
  pages = {253--271},
  year = {2000},
  doi = {10.1215/S0012-7094-00-10223-2}
}

@misc{LZsrc,
  author = {Li, Yan and Zhao, Zhiwen},
  title = {Higher integrability for parabolic {$p$}-{Laplace} equations with gradient-dependent sources},
  howpublished = {Preprint available at \href{https://arxiv.org/abs/2611.17154}{arXiv:2611.17154}},
  year = {2026},
  eprint = {2611.17154},
  archivePrefix = {arXiv},
  primaryClass = {math.AP}
}

@article{OS,
  author = {Ohnuma, M. and Sato, K.},
  title = {Singular degenerate parabolic equations with applications to the {$p$}-{Laplace} diffusion equation},
  journal = {Comm. Partial Differential Equations},
  volume = {22},
  number = {3-4},
  pages = {381--411},
  year = {1997},
  doi = {10.1080/03605309708821268}
}

@article{Sil,
  author = {Siltakoski, J.},
  title = {Equivalence of viscosity and weak solutions for a {$p$}-parabolic equation},
  journal = {J. Evol. Equ.},
  volume = {21},
  pages = {2047--2080},
  year = {2021},
  doi = {10.1007/s00028-020-00666-y}
}

@article{MPR,
  author = {Manfredi, J. J. and Parviainen, M. and Rossi, J. D.},
  title = {An asymptotic mean value characterization for a class of nonlinear parabolic equations related to tug-of-war games},
  journal = {SIAM J. Math. Anal.},
  volume = {42},
  number = {5},
  pages = {2058--2081},
  year = {2010},
  doi = {10.1137/100782073}
}

@article{Does,
  author = {Does, K.},
  title = {An evolution equation involving the normalized {$p$}-{Laplacian}},
  journal = {Commun. Pure Appl. Anal.},
  volume = {10},
  number = {1},
  pages = {361--396},
  year = {2011},
  doi = {10.3934/cpaa.2011.10.361}
}

@misc{LLYZb,
  author = {Lee, Se-Chan and Lian, Yuanyuan and Yun, Hyungsung and Zhang, Kai},
  title = {Boundary {H\"older} gradient estimates for parabolic {$p$}-{Laplace} type equations},
  howpublished = {Preprint available at \href{https://arxiv.org/abs/2506.01018}{arXiv:2506.01018}},
  year = {2025},
  eprint = {2506.01018},
  archivePrefix = {arXiv},
  primaryClass = {math.AP}
}

@misc{WangAs,
  author = {Wang, Jiangwen},
  title = {Asymptotic gradient regularity for degenerate or singular fully nonlinear parabolic equations},
  howpublished = {Preprint available at \href{https://arxiv.org/abs/2610.23683}{arXiv:2610.23683}},
  year = {2026},
  eprint = {2610.23683},
  archivePrefix = {arXiv},
  primaryClass = {math.AP}
}

@incollection{BC,
  author = {B{\'e}nilan, P. and Crandall, M. G.},
  title = {Regularizing effects of homogeneous evolution equations},
  booktitle = {Contributions to Analysis and Geometry},
  publisher = {Johns Hopkins Univ. Press},
  address = {Baltimore, MD},
  pages = {23--39},
  year = {1981}
}

@article{Hau,
  author = {Hauer, D.},
  title = {Regularizing effect of homogeneous evolution equations with perturbation},
  journal = {Nonlinear Anal.},
  volume = {206},
  pages = {112245},
  year = {2021},
  doi = {10.1016/j.na.2021.112245}
}

@misc{HLZsing,
  author = {Hao, Xia and Li, Yan and Zhao, Zhiwen},
  title = {Local behavior for solutions to inhomogeneous singular parabolic {$p$}-{Laplace} equations},
  howpublished = {Preprint available at \href{https://arxiv.org/abs/2609.18815}{arXiv:2609.18815}},
  year = {2026},
  eprint = {2609.18815},
  archivePrefix = {arXiv},
  primaryClass = {math.AP}
}

@article{LObs,
  author = {Lindqvist, P.},
  title = {On the time derivative in an obstacle problem},
  journal = {Rev. Mat. Iberoam.},
  volume = {28},
  number = {2},
  pages = {577--590},
  year = {2012},
  doi = {10.4171/RMI/685}
}

@article{LSing,
  author = {Lindqvist, P.},
  title = {The time derivative in a singular parabolic equation},
  journal = {Differential Integral Equations},
  volume = {30},
  number = {9-10},
  pages = {795--808},
  year = {2017},
  doi = {10.57262/die/1495850427}
}

@article{CM,
  author = {Cianchi, A. and Maz'ya, V. G.},
  title = {Second-order regularity for parabolic {$p$}-{Laplace} problems},
  journal = {J. Geom. Anal.},
  volume = {30},
  number = {2},
  pages = {1565--1583},
  year = {2020},
  doi = {10.1007/s12220-019-00213-3}
}

@article{HL,
  author = {H{\o}eg, F. A. and Lindqvist, P.},
  title = {Regularity of solutions of the parabolic normalized {$p$}-{Laplace} equation},
  journal = {Adv. Nonlinear Anal.},
  volume = {9},
  number = {1},
  pages = {7--15},
  year = {2020},
  doi = {10.1515/anona-2018-0091}
}

@article{DPZZ,
  author = {Dong, H. and Peng, F. and Zhang, Y. R.-Y. and Zhou, Y.},
  title = {{Hessian} estimates for equations involving {$p$}-{Laplacian} via a fundamental inequality},
  journal = {Adv. Math.},
  volume = {370},
  pages = {107212},
  year = {2020},
  doi = {10.1016/j.aim.2020.107212}
}

@article{FPS23,
  author = {Feng, Y. and Parviainen, M. and Sarsa, S.},
  title = {A systematic approach on the second order regularity of solutions to the general parabolic {$p$}-{Laplace} equation},
  journal = {Calc. Var. Partial Differential Equations},
  volume = {62},
  number = {7},
  year = {2023},
  doi = {10.1007/s00526-023-02537-z},
  note = {Paper No.~204}
}

@misc{LYnorm,
  author = {Lee, Se-Chan and Yun, Hyungsung},
  title = {Time derivative estimates for normalized parabolic {$p$}-{Laplace} equations},
  howpublished = {Preprint available at \href{https://arxiv.org/abs/2609.15501}{arXiv:2609.15501}},
  year = {2026},
  eprint = {2609.15501},
  archivePrefix = {arXiv},
  primaryClass = {math.AP}
}

@article{BLS,
  author = {Brasco, L. and Lindgren, E. and Str{\"o}mqvist, M.},
  title = {Continuity of solutions to a nonlinear fractional diffusion equation},
  journal = {J. Evol. Equ.},
  volume = {21},
  number = {4},
  pages = {4319--4381},
  year = {2021},
  doi = {10.1007/s00028-021-00721-2}
}

@article{LiaoF,
  author = {Liao, N.},
  title = {{H\"older} regularity for parabolic fractional {$p$}-{Laplacian}},
  journal = {Calc. Var. Partial Differential Equations},
  volume = {63},
  number = {1},
  year = {2024},
  doi = {10.1007/s00526-023-02627-y},
  note = {Paper No.~22}
}

@misc{GJSfrac,
  author = {Giovagnoli, D. and Jesus, D. and Silvestre, L.},
  title = {{H\"older} gradient estimates for fractional {$p$}-caloric functions},
  howpublished = {Preprint available at \href{https://arxiv.org/abs/2609.20097}{arXiv:2609.20097}},
  year = {2026},
  eprint = {2609.20097},
  archivePrefix = {arXiv},
  primaryClass = {math.AP}
}

@misc{LZtime,
  author = {Li, Yan and Zhao, Zhiwen},
  title = {Local regularity for solutions to singular and degenerate quasilinear parabolic equations},
  howpublished = {Preprint available at \href{https://arxiv.org/abs/2610.37538}{arXiv:2610.37538}},
  year = {2026},
  eprint = {2610.37538},
  archivePrefix = {arXiv},
  primaryClass = {math.AP}
}

@article{GLT,
  author = {Garain, P. and Lindgren, E. and Tavakoli, A.},
  title = {Higher {H\"older} regularity for a subquadratic nonlocal parabolic equation},
  journal = {J. Differential Equations},
  volume = {419},
  pages = {253--290},
  year = {2025},
  doi = {10.1016/j.jde.2024.11.024}
}

@misc{JSU,
  author = {Jesus, D. and Sobral, A. and Urbano, J. M.},
  title = {Fractional {$p$}-caloric functions are {Lipschitz}},
  howpublished = {Preprint available at \href{https://arxiv.org/abs/2603.12065}{arXiv:2603.12065}},
  year = {2026},
  eprint = {2603.12065},
  archivePrefix = {arXiv},
  primaryClass = {math.AP}
}
\end{document}